\documentclass[letterpaper,11pt]{article}
\usepackage{tikz}
\usetikzlibrary{arrows.meta, positioning, shapes.geometric}
\usepackage[utf8]{inputenc}
\usepackage[english]{babel}
\usepackage{algorithm}
\usepackage{algpseudocode}
\usepackage{latexsym}
\usepackage{amssymb}
\usepackage{amsthm}
\usepackage{mathrsfs}
\usepackage{amstext}
\usepackage{graphicx} 
\usepackage{amsfonts}
\usepackage{wrapfig}
\usepackage{sidecap} 
\usepackage{latexsym}
\usepackage{pdfpages}
\usepackage{epic}
\usepackage{fullpage}
\usepackage{color}
\usepackage{curves}
\usepackage{subfigure}
\usepackage{setspace}
\usepackage{amsmath}
\numberwithin{equation}{section}
\usepackage{anysize}
\usepackage{rotating}
\usepackage{enumerate} 
\usepackage{hyperref}
\usepackage{bbm}
\usepackage{dsfont}
\usepackage{graphicx}
\usepackage{subfigure}

\newtheorem{theorem}{Theorem}[section] 
\newtheorem{definition}[theorem]{Definition}
\newtheorem{hypothesis}[theorem]{Hypothesis}
\newtheorem{corollary}[theorem]{Corollary}
\newtheorem{proposition}[theorem]{Proposition}
\newtheorem{lemma}[theorem]{Lemma}
\newtheorem{remark}[theorem]{Remark}

\def\1e{\mathds{1}}

\def\Re{\mathds{R}}

\def\R{{\mathbb R}}

\def\K{{\mathbb K}}

\def\W{{\mathscr{W}}}

\newcommand{\norm}[1]{\left\Vert#1\right\Vert}

\renewcommand{\leq}{\leqslant}
\renewcommand{\geq}{\geqslant}
\numberwithin{equation}{section}

\def\vphan{\vphantom{\bigl|}}

\def\setc#1#2{
    \left\{
    \mskip 2mu #1 \mskip 2mu
    \left| \vphan\vphantom{#1#2} \right.
    \mskip 2mu #2 \mskip 2mu
    \right\}
    }

\def\mod#1{|\mskip 1mu #1 \mskip 1mu|}

\def\norm#1{\| \mskip 1mu #1 \mskip 1mu \|}
\def\normc#1{
    \left\|
    \mskip 2mu #1 \vphan \mskip 2mu
    \right\|
    }

\def\segco#1#2{[#1, #2)}
\def\segoc#1#2{(#1, #2]}

\title{Source Time Reversal Method in Elasticity with Regularization by Mollifiers}
\author{
Pierre Mar\'echal\thanks{Institut de Mathématiques de Toulouse, Université Paul Sabatier, Email: pierre.marechal@math.univ-toulouse.fr,  Toulouse, France.}
	\and
    Jaime H. Ortega\thanks{Centro de Modelamiento Matem\'atico (CMM) IRL 2807 CNRS-UChile and Departamento de Ingenier\'ia Matem\'atica (DIM), Universidad de Chile, Email: jortega@dim.uchile.cl, Santiago, Chile.}
    \and
	Javier Ram\'irez-Ganga\thanks{Centro de Modelamiento Matem\'atico (CMM) IRL 2807 CNRS-UChile and Departamento de Ingenier\'ia Matem\'atica (DIM), Universidad de Chile, Email: jramirez@dim.uchile.cl, Santiago, Chile.}
	\and
    Victor Ramos\thanks{ Departamento de Ingenier\'ia Matem\'atica (DIM), Universidad de Chile, Email: vramos@dim.uchile.cl, Santiago, Chile.}
    }

\begin{document}
\maketitle
\begin{abstract}
We address the inverse problem of reconstructing a spatial seismic source $\boldsymbol{f}(\boldsymbol{x})$ from boundary measurements of the displacement velocity, in the framework of linear elasticity in homogeneous isotropic media, under the separability assumption $s(\boldsymbol{x},t) = \boldsymbol{f}(\boldsymbol{x})g(t)$ with known temporal profile $g$. Following the Source Time Reversal (STR) methodology, the reconstruction reduces to solving a Volterra integral equation of the first kind that links the measured boundary data to the boundary trace of an auxiliary source-free problem. This deconvolution step is severely ill-posed and dictates the quality of the final reconstruction. We propose a new regularization strategy based on \emph{variational mollification}, which reconstructs a convolution-smoothed version of the unknown by minimizing a quadratic functional with a frequency-dependent penalty. The mollifier width controls the frequency scale at which attenuation becomes appreciable. We prove that the regularized problem is well posed, establish an explicit error bound for exact data, and show that the method is consistent as $\beta\to0^{+}$ for square-integrable traces under the stated kernel assumptions, and convergent for noisy data under an a priori choice of the mollifier width $\beta$. The forward and backward problems are discretized by continuous Lagrange finite elements with an explicit central-difference time scheme and a first-order absorbing boundary condition. In two-dimensional experiments with three temporal profiles, the methods perform comparably on noise-free data. Under additive Gaussian noise at nominal levels of $15\%$ to $40\%$, the ratio of the mean Tikhonov error to the mean mollification error ranges from $1.5$ to $3.4$ across the nine tested configurations. Mollification also gives a lower error in each of the $45$ paired noise realizations.
\end{abstract}



\section{Introduction}

The reconstruction of seismic sources from boundary measurements is a long-standing inverse problem with applications ranging from earthquake monitoring to mining safety. In the context of \emph{induced seismicity}  the seismic activity triggered by operations such as mining or hydraulic fracturing it is often realistic to assume that the source admits the separable form $\boldsymbol{f}(\boldsymbol{x})g(t)$, with a known temporal profile $g$ and an unknown spatial distribution $\boldsymbol{f}$ to be reconstructed from displacement velocities recorded along the boundary of the region of interest {\cite{yamamoto1995stability,BREVIS20191358}}. This formulation, introduced in \cite{MR3600633} for acoustic waves and extended to linear elasticity in \cite{BREVIS20191358}, gives rise to the \emph{Source Time Reversal} (STR) method, a variant of the classical time-reversal mirror of Fink \cite{MFink_1993} that exploits the temporal information $g(t)$ to convert the source problem into an auxiliary initial-value problem without source. The advantage of working in the elastic regime, rather than within the acoustic approximation classically employed in seismic studies, has been  documented in \cite{cance2015validity}: the elastic system captures the coupling between compressional and shear waves intrinsic to ground motion and avoids the systematic biases introduced by acoustic models in heterogeneous media.

The success of the STR pipeline hinges on a single critical step: the recovery of the boundary trace of the auxiliary problem, denoted $m_v$, from the measured displacement velocity $m_u$.
{{More precisely, the inverse problem considered in this work can be formulated as follows: given boundary measurements of the displacement velocity
\[
\partial_t u(y,t), \qquad (y,t)\in \partial\Omega\times(0,T),
\]
generated by the elastic system
\[
\rho \partial_t^2 u - L_{\mu,\lambda}u = f(x)g(t),
\]
where the temporal source profile \(g(t)\) is assumed known, reconstruct the unknown spatial distribution \(f(x)\). Through the Source Time Reversal methodology, this inverse source problem is reduced to the recovery of an auxiliary boundary trace \(m_v\) from the Volterra convolution equation
\[
m_u(y,t)=\int_0^t m_v(y,t-\tau)g(\tau)\,d\tau,
\]
which constitutes the central analytical difficulty of the reconstruction procedure. Since this deconvolution problem is severely ill-posed, stable recovery of \(m_v\) requires an appropriate regularization strategy, and the quality of the final source reconstruction depends critically on this step.}}

One regularization strategy for this deconvolution step was proposed in \cite{BREVIS20191358}. It uses a zero-order Tikhonov filter,
\begin{equation*}
   \mathcal{A}(m_u,g) \;=\; \mathcal{F}^{-1}\!\left(\frac{\mathcal{F}(m_u)\,\overline{\mathcal{F}(g)}}{|\mathcal{F}(g)|^2 + c_0}\right),
\end{equation*}
which restores stability through the addition of a small constant $c_0>0$. 
{
In this filter, $c_0$ is independent of frequency, but the attenuation of an exact trace component depends on the magnitude of the convolution symbol through the factor $|\widehat g|^2/(|\widehat g|^2+c_0)$.}

{{The main contribution of the present work is to propose, analyse, and implement another regularization strategy that is structurally distinct from the previous approaches and naturally tailored to deconvolution problems:}}
\emph{{called mollification}}. Originally rooted in the theory of partial differential equations \cite{friedrichs1944identity,schuster2007method},{{mollifiers entered the field of inverse problems in the 1980s as smoothing operators applied to noisy data prior to explicit inversion \cite{louis1990mollifier}. In essence, they regularize unstable reconstructions by locally averaging the data and damping high-frequency oscillations.}}

The approach was substantially generalized through inner-product duality \cite{louis1990mollifier}, leading to the \emph{method of approximate inverse} \cite{schuster2007method}, which extends mollification to operator equations whose adjoint admits explicit solutions. A complementary variational formulation was introduced in \cite{lannes1987stabilized} for the regularization of Fourier synthesis and deconvolution, and its consistency was further investigated in \cite{alibaud2009variational,bonnefond2009variational}. More recently, \cite{hohage2022mollifier} established that mollification applied to deconvolution achieves \emph{order-optimal convergence rates}, placing it on a sound theoretical footing while exhibiting markedly different behaviour from the classical schemes in practice.

The conceptual cornerstone of mollification is the deliberate renunciation of \emph{exact} deconvolution: rather than attempting to recover $m_v$ itself --- which is intrinsically unstable --- one reconstructs a convolution-smoothed version $\varphi_\beta * m_v$, where $(\varphi_\beta)_{\beta\in(0,1]}$ is an approximation of the identity. The parameter $\beta$ controls the width of the mollifier, and hence the effective resolution of the reconstruction. In the variational form adopted in this work, $\varphi_\beta * m_v$ is recovered as the unique minimizer of
\begin{equation*}
   m \;\longmapsto\; \tfrac{1}{2}\,\| \varphi_\beta * m_u - g * m \|^2 + \tfrac{1}{2}\,\| m - \varphi_\beta * m \|^2,
\end{equation*}
in which the second term penalizes departures of $m$ from its convolution-smoothed counterpart. The resulting filter, expressed in the frequency domain, takes the form
\begin{equation*}
   \Phi_{\mathrm{moll}}(\nu) \;=\; \frac{\overline{\hat{g}}(\nu)\,\hat{\varphi}_\beta(\nu)}{|\hat{g}(\nu)|^2 + |1 - \hat{\varphi}_\beta(\nu)|^2},
\end{equation*}
Unlike zero-order Tikhonov regularization, which adds a frequency-independent term to the denominator, Gaussian mollification uses a penalty that vanishes at zero frequency and increases with frequency magnitude. By choosing the mollifier width $\beta$, the practitioner controls the frequency scale at which attenuation becomes appreciable. This can help preserve useful signal content while limiting noise amplification when that content lies in a sufficiently well-conditioned band. Here $\beta$ sets the resolution rather than weighting the two terms of the quadratic functional.

We complement the theoretical framework with a careful finite element implementation. Both the forward problem equipped with a first-order absorbing boundary condition to emulate the unbounded medium and the backward time-reversed problem are discretized using continuous Lagrange elements, with an explicit central-difference scheme for time integration. 
{The deconvolution step itself is handled via the Fast Fourier Transform, with the regularization filter applied multiplicatively in the frequency domain. We then conduct a systematic numerical comparison of Tikhonov regularization and mollification on synthetic two-dimensional configurations, with and without noise, to compare reconstruction accuracy in the configurations tested.}

The paper is organised as follows. Section~\ref{sec:str} introduces the
linear elasticity model, recalls the Source Time Reversal method, and
reduces the inverse source problem to a temporal deconvolution problem.
Section~\ref{Mollification} presents the variational mollification method
and analyses the resulting reconstruction operator.
Section~\ref{implementation} describes the finite element and FFT
implementation. Section~\ref{sec6} establishes error estimates and proves
convergence for exact and noisy data. Section~\ref{numerical} presents
the numerical experiments.

\section{The Source Time Reversal method in linear elasticity}\label{sec:str}

This section summarizes the known results on which the rest of the paper relies: the elastic model, the reduction of the inverse source problem to a source-free initial-value problem, and the local energy decay that justifies time reversal on a bounded domain.

Following \cite{BREVIS20191358}, let $n\in\{2,3\}$ and consider a homogeneous isotropic elastic medium with constant density $\rho>0$ and constant Lam\'e parameters $\mu>0$ and $\lambda$, with $\lambda+2\mu>0$. Bold letters denote vector-valued functions; in particular, $\boldsymbol{u}:\mathbb{R}^n\times(0,T)\to\mathbb{R}^n$ is the displacement field. The strain and stress tensors are
\[
  \boldsymbol{\varepsilon}(\boldsymbol{u})=\tfrac12\big(\nabla\boldsymbol{u}+\nabla\boldsymbol{u}^{T}\big),
  \qquad
  \boldsymbol{\sigma}(\boldsymbol{u})=2\mu\,\boldsymbol{\varepsilon}(\boldsymbol{u})+\lambda\,(\nabla\cdot\boldsymbol{u})\,\mathrm{Id},
\]
and the associated elastic operator is
\[
  L_{\mu,\lambda}\boldsymbol{u}:=\nabla\cdot\boldsymbol{\sigma}(\boldsymbol{u})
  =\mu\,\Delta\boldsymbol{u}+(\lambda+\mu)\,\nabla(\nabla\cdot\boldsymbol{u}).
\]
Elastic waves combine compressional and shear components, which propagate at the speeds
\[
  c_P=\sqrt{\frac{\lambda+2\mu}{\rho}}
  \qquad\text{and}\qquad
  c_S=\sqrt{\frac{\mu}{\rho}},
\]
respectively. More precisely, if $\boldsymbol{u}=\nabla\phi+\operatorname{curl}\boldsymbol{\psi}$ solves $\rho\,\partial_t^2\boldsymbol{u}-L_{\mu,\lambda}\boldsymbol{u}=0$, then $\phi$ and $\boldsymbol{\psi}$ satisfy wave equations with speeds $c_P$ and $c_S$. Here $\operatorname{curl}$ denotes the usual curl in $\mathbb{R}^3$; in $\mathbb{R}^2$ the potential $\psi$ is scalar and $\operatorname{curl}\psi:=(\partial_{x_2}\psi,\,-\partial_{x_1}\psi)$.

Let $\Omega\subset\mathbb{R}^n$ be a bounded Lipschitz domain. We consider separable sources $\boldsymbol{f}(\boldsymbol{x})g(t)$, in which the spatial distribution $\boldsymbol{f}$ is unknown and compactly supported in $\Omega$, while the temporal profile $g$ is known, real-valued, integrable, and supported in $[0,T)$. The displacement generated by such a source in the unbounded medium solves
\begin{equation}\label{source-eq}
  \begin{cases}
    \rho\,\partial_t^2\boldsymbol{u}-L_{\mu,\lambda}\boldsymbol{u}=\boldsymbol{f}(\boldsymbol{x})\,g(t), & \text{in }\mathbb{R}^n\times(0,T),\\
    \boldsymbol{u}(\cdot,0)=0, & \text{in }\mathbb{R}^n,\\
    \partial_t\boldsymbol{u}(\cdot,0)=0, & \text{in }\mathbb{R}^n,
  \end{cases}
\end{equation}
and geophones placed on $\partial\Omega$ record the displacement velocity
\[
  m_{\boldsymbol{u}}(\boldsymbol{y},t):=\partial_t\boldsymbol{u}(\boldsymbol{y},t),\qquad(\boldsymbol{y},t)\in\partial\Omega\times(0,T).
\]
The inverse problem is to recover $\boldsymbol{f}$ from $m_{\boldsymbol{u}}$ and $g$.

The STR method \cite{MR3600633,BREVIS20191358} exploits the knowledge of $g$ to remove the source term. To this end, consider the source-free problem in which $\boldsymbol{f}$ enters as an initial velocity,
\begin{equation}\label{inic-eq}
  \begin{cases}
    \rho\,\partial_t^2\boldsymbol{v}-L_{\mu,\lambda}\boldsymbol{v}=0, & \text{in }\mathbb{R}^n\times(0,T),\\
    \boldsymbol{v}(\cdot,0)=0, & \text{in }\mathbb{R}^n.\\
    \partial_t\boldsymbol{v}(\cdot,0)=\rho^{-1}\boldsymbol{f}, & \text{in }\mathbb{R}^n.
  \end{cases}
\end{equation}
By Duhamel's principle \cite{MR2597943}, the solutions of \eqref{source-eq} and \eqref{inic-eq} are related by
\begin{equation}\label{identity}
  \boldsymbol{u}(\boldsymbol{x},t)=\int_0^t\boldsymbol{v}(\boldsymbol{x},t-\tau)\,g(\tau)\,d\tau .
\end{equation}
Since $\boldsymbol{v}(\cdot,0)=0$, differentiating \eqref{identity} in time gives
\[
  \partial_t\boldsymbol{u}(\boldsymbol{x},t)=\int_0^t\partial_t\boldsymbol{v}(\boldsymbol{x},t-\tau)\,g(\tau)\,d\tau .
\]
Denoting by
\[
  m_{\boldsymbol{v}}(\boldsymbol{y},t):=\partial_t\boldsymbol{v}(\boldsymbol{y},t),\qquad(\boldsymbol{y},t)\in\partial\Omega\times(0,T),
\]
the boundary trace of the auxiliary velocity, we obtain, for every receiver $\boldsymbol{y}\in\partial\Omega$, the Volterra equation of the first kind
\begin{equation}\label{3.8}
  m_{\boldsymbol{u}}(\boldsymbol{y},t)=\int_0^t m_{\boldsymbol{v}}(\boldsymbol{y},t-\tau)\,g(\tau)\,d\tau,\qquad t\in(0,T).
\end{equation}
In other words, at each receiver and for each component, the measured data are the causal convolution in time of the unknown trace $m_{\boldsymbol{v}}$ with the known profile $g$.

The interest of $m_{\boldsymbol{v}}$ is that it determines $\boldsymbol{f}$ through time reversal. Indeed, $\boldsymbol{w}:=\partial_t\boldsymbol{v}$ solves the same elastic equation, with initial value $\boldsymbol{w}(\cdot,0)=\rho^{-1}\boldsymbol{f}$ and boundary trace $\boldsymbol{w}|_{\partial\Omega}=m_{\boldsymbol{v}}$. If the terminal data $\boldsymbol{w}(\cdot,T)$ and $\partial_t\boldsymbol{w}(\cdot,T)$ were known in $\Omega$, solving the elastic equation in $\Omega$ backward in time, with Dirichlet datum $m_{\boldsymbol{v}}$ on $\partial\Omega$, would therefore return $\boldsymbol{f}=\rho\,\boldsymbol{w}(\cdot,0)$ exactly. These terminal data are not available, but they become negligible for large $T$, as guaranteed by the following local energy decay result, stated here for problem \eqref{inic-eq}.

\begin{theorem}[\cite{BREVIS20191358}]\label{decayelasttheo}
Let $\boldsymbol{v}$ be the solution of \eqref{inic-eq}, and assume that $\rho^{-1}\boldsymbol{f}=\nabla r+\operatorname{curl}\boldsymbol{s}$, where $r\in L^2(\mathbb{R}^n)$ and $\boldsymbol{s}\in L^2(\mathbb{R}^n)^{2n-3}$ are supported in $\Omega$ (so that $\boldsymbol{s}$ is scalar when $n=2$). Then, for every multi-index $\boldsymbol{\alpha}=(\alpha_0,\dots,\alpha_n)$, there exist $\tilde T>0$ and $C=C(\Omega,\boldsymbol{\alpha},n)$ such that, for all $\boldsymbol{x}\in\Omega$ and all $t>\tilde T$,
\[
  \big|\partial_t^{\alpha_0}\partial_{x_1}^{\alpha_1}\cdots\partial_{x_n}^{\alpha_n}\boldsymbol{v}(\boldsymbol{x},t)\big|
  \leq C\,\kappa_n(t)\,\big(\|r\|_{L^2(\Omega)}+\|\boldsymbol{s}\|_{L^2(\Omega)}\big),
  \qquad
  \kappa_n(t)=
  \begin{cases}
    t^{-1-\alpha_0}, & n=2,\\
    e^{-\delta t}, & n=3,
  \end{cases}
\]
where $\delta=\delta(\mu,\lambda,\rho)>0$.
\end{theorem}

The decay is thus polynomial in two dimensions and exponential in three. In view of this result, we fix $\varepsilon>0$ such that $T-\varepsilon>\tilde T$, together with a smooth cut-off function $\phi_\varepsilon$ equal to $1$ on $[0,T-\varepsilon]$ and vanishing, with all its derivatives, at $t=T$; an explicit choice is given in Subsection~\ref{sec:BP}. For a boundary datum $\boldsymbol{b}$ on $\partial\Omega\times(0,T)$, we then consider the backward problem with homogeneous terminal conditions
\begin{equation}\label{3.9}
  \begin{cases}
    \rho\,\partial_t^2\tilde{\boldsymbol{w}}-L_{\mu,\lambda}\tilde{\boldsymbol{w}}=0, & \text{in }\Omega\times(0,T),\\
    \tilde{\boldsymbol{w}}(\cdot,T)=0,& \text{in }\Omega,\\
    \partial_t\tilde{\boldsymbol{w}}(\cdot,T)=0, & \text{in }\Omega,\\
    \tilde{\boldsymbol{w}}=\boldsymbol{b}, & \text{on }\partial\Omega\times(0,T).
  \end{cases}
\end{equation}
For $\boldsymbol{b}=m_{\boldsymbol{v}}\,\phi_\varepsilon$, the field $\rho\,\tilde{\boldsymbol{w}}(\cdot,0)$ approximates $\boldsymbol{f}$, with an accuracy that, by Theorem~\ref{decayelasttheo}, improves as $T$ grows and depends on the dimension $n$.

The trace $m_{\boldsymbol{v}}$, however, is not measured and must be recovered from $m_{\boldsymbol{u}}$ by solving \eqref{3.8}. Let $\mathcal{A}_0(m_{\boldsymbol{u}},g)=m_{\boldsymbol{v}}$ denote the exact solution operator of this equation. Formally, $\mathcal{A}_0$ amounts to dividing by the Fourier transform of $g$, an operation that is unstable because $\widehat g$ vanishes at infinity and, for some profiles, at isolated frequencies; this is made precise in Section~\ref{Mollification}. In \cite{BREVIS20191358}, $\mathcal{A}_0$ is replaced by a Tikhonov-regularized filter; here we replace it by the mollification operator $\mathcal{A}_{0,\beta}$ introduced in Subsection~\ref{sec:mollimpl}. The complete reconstruction procedure thus consists of three steps: the displacement velocity $m_{\boldsymbol{u}}$ is recorded on $\partial\Omega\times(0,T)$; the regularized trace $m_{\boldsymbol{v}}^{\beta}=\mathcal{A}_{0,\beta}(m_{\boldsymbol{u}},g)$ is computed receiver by receiver; and problem \eqref{3.9} is solved with $\boldsymbol{b}=m_{\boldsymbol{v}}^{\beta}\,\phi_\varepsilon$, yielding the reconstruction $\widetilde{\boldsymbol{f}}=\rho\,\tilde{\boldsymbol{w}}(\cdot,0)$. The accuracy of this procedure is governed by the deconvolution step, which is the subject of the remainder of the paper.

\section{Mollification}\label{Mollification}

Mollifiers find their roots in the field of partial differential equations 
The term {\sl mollification} itself appeared in the community of inverse problems during the eighties. In the original works on the subject, mollifiers were merely used to smooth the data prior to explicit inversion. The reader may refer to the
book by Murio  \cite{murio2011mollification}, which presents a compilation of results on the approach. 
In \cite{louis1990mollifier}, an alternative approach is proposed, that is based on inner product duality. This
approach is now referred to as {\sl the method of approximate inverses} (see \cite{schuster2007method}). This approach opened the way to application of the concept of mollification to inverse problems in which the operator has no explicit inverse, but in which the
{\sl adjoint equation} has explicit solutions. 
A variational formulation also appeared in the same period of time.
To the best of our knowledge, the first occurrence of the variational approach can be found in \cite{lannes1987stabilized},
devoted to the regularization of the problems of Fourier synthesis and deconvolution. This variational formulation was subsequently
further studied in \cite{alibaud2009variational} and in  \cite{bonnefond2009variational}, references in which
the consistency of this variational formulation was explored. Let us finally mention  \cite{hohage2022mollifier}, in which it
was shown in particular that mollification applied to deconvolution reaches order-optimal convergence rates.

For each fixed value of  $y$, the function $m_{\boldsymbol{v}}(\boldsymbol{y},\cdot)$ is a solution to the equation 
\begin{equation}
\label{deconvolution-problem}
T_g m=m_{\boldsymbol{u}}(\boldsymbol{y},\cdot),
\end{equation}
in which the operator $T_g$ is the operator of convolution by  $g$. It seems reasonable to assume that $g$ is an integrable function, so that $T_g$ maps $L^2(\Re)$ into itself. We therefore search for a solution that {\it a priori} belongs to $L^2(\Re)$, but regularity will be imposed by our particular regularization principle. Notice that, as a compactly supported function, $g$ has an entire Fourier transform.

It is well known that the above deconvolution problem is an ill-posed problem. Even if we assume that the set 
$$
\hat{g}^{-1}(\{0\})=\setc{\tau\in\Re}{\hat{g}(\tau)=0}
$$
has (Lebesgue) measure zero, in which case $T_g$ is injective, it remains that the pseudoinverse $T_g^\dagger$ is unbounded, causing instability of the reconstruction.


{
Through the Fourier transform, $T_g$ becomes the operator of multiplication by $\widehat g$, so that its spectrum is the essential range of $\widehat g$ (Lemma  \ref{lem:mult-spectrum} below). Since $g\in L^1(\mathbb{R})$, the Riemann--Lebesgue lemma gives $\widehat g\in C_0(\mathbb{R})$, and for a continuous symbol the essential range is the closure of the ordinary range; hence 
$$ 
  \sigma(T_g)=\overline{\widehat g(\mathbb{R})}=\widehat g(\mathbb{R})\cup\{0\},
$$
a compact connected subset of the complex plane containing the origin. That $0\in\sigma(T_g)$ holds even when $\widehat g$ does not vanish at any finite frequency, since the value $0$ is attained in the limit $|\omega|\to\infty$. The spectrum is, however, a subset of $\mathbb{C}$, and in general a curve rather than a real interval: the temporal profiles considered here are causal, so that $\widehat g$ is genuinely complex-valued, and the Hermitian symmetry $\widehat g(-\omega)=\overline{\widehat g(\omega)}$, available whenever $g$ is real, does not make $\widehat g$ real. A real interval is obtained precisely in the self-adjoint case, that is, when $g$ is real and even. What is a real interval in the present setting is the spectrum of the normal operator that enters the normal equation,
$$
  \sigma\big(T_g^{*}T_g\big)=\big[\,0,\;\|\widehat g\|_{\infty}^{2}\,\big],
$$
and it is the accumulation of this spectrum at the origin that expresses the ill-posedness of  \eqref{deconvolution-problem}. Two properties must be kept distinct (Corollary \ref{cor:spectrum-Tg}): $T_g$ is injective if and only if $\widehat g\neq 0$ almost everywhere, which does hold for the profiles used in Section \ref{numerical} (Remark \ref{rem:profiles-zeros}); and, even then, the inverse $T_g^{-1}\colon\operatorname{Ran}(T_g)\to L^2(\mathbb{R})$ is bounded if and only if $\operatorname*{ess\,inf}_{\omega\in\mathbb{R}}|\widehat g(\omega)|>0$, a condition that no integrable profile can satisfy, precisely because $\widehat g$
vanishes at infinity. The deconvolution problem is therefore ill-posed for every $g\in L^1(\mathbb{R})$, whether or not $T_g$ is injective.}

{
\begin{lemma}[Spectrum of a multiplication operator]\label{lem:mult-spectrum} Let $\varphi\in L^\infty(\mathbb{R})$ and let $M_\varphi u:=\varphi\,u$ define a bounded operator on $L^2(\mathbb{R})$. Then
$$
  \sigma(M_\varphi)=\operatorname{ess\,ran}(\varphi):=
  \Big\{\lambda\in\mathbb{C}:
  \big|\{\omega\in\mathbb{R}:|\varphi(\omega)-\lambda|<\varepsilon\}\big|>0
  \ \text{ for every }\varepsilon>0\Big\}.
$$
If, in addition, $\varphi$ is continuous, then $\operatorname{ess\,ran}(\varphi)=\overline{\varphi(\mathbb{R})}$.
\end{lemma}

\begin{corollary}\label{cor:spectrum-Tg}
Let $g\in L^1(\mathbb{R})$, $g\neq0$, and let $T_g m=g*m$ on $L^2(\mathbb{R})$.
Then: 
\begin{enumerate}
\item[(i)] $\|T_g\|=\|\widehat g\|_{\infty}=\max_{\omega}|\widehat g(\omega)|$
and $\sigma(T_g)=\widehat g(\mathbb{R})\cup\{0\}$, a compact connected subset of
$\mathbb{C}$ containing $0$;
\item[(ii)] $\sigma\big(T_g^{*}T_g\big)=\big[0,\|\widehat g\|_{\infty}^{2}\big]$;
\item[(iii)] $T_g$ is injective if and only if $\widehat g(\omega)\neq0$ for
almost every $\omega$;
\item[(iv)] if $T_g$ is injective, then $T_g^{-1}\colon\operatorname{Ran}(T_g)\to L^2(\mathbb{R})$ is bounded if and only
if $\operatorname*{ess\,inf}_{\omega}|\widehat g(\omega)|>0$; this never occurs
for $g\in L^1(\mathbb{R})$.
\end{enumerate}
\end{corollary}

\noindent
For the proofs of  Lemma \ref{lem:mult-spectrum} see \cite{Borthwick2020} theorem 4.5. The proof of Corollary \ref{cor:spectrum-Tg} is  given in Appendix  \ref{app:proofs}.

{The preceding observations make it clear that regularization is needed. In the literature on the problem under study, the Tikhonov regularization has been proposed. We briefly outline its drawback now so as to motivate our approach.}}


Tikhonov regularization may be regarded as a perturbation of the normal equation $T_g^*T_g m=T_g^*m_{\boldsymbol{u}}(\boldsymbol{y},\cdot)$ that avoids accumulation to zero of the spectrum of $T_g^*T_g$.
The Tikhonov-regularized normal equation reads:
\begin{equation}
\label{tikhonov-reg-norm-eq}
(T_g^*T_g+\alpha I)m=T_g^*m_{\boldsymbol{u}}(\boldsymbol{y},\cdot),
\end{equation}
in which  $I$ denotes the identity of $L^2(\Re)$ and $\alpha$ is the so-called regularization parameter. Equation  \eqref{tikhonov-reg-norm-eq} corresponds to the minimization of the functional
$$
m\mapsto
\frac{1}{2}\normc{m_{\boldsymbol{u}}(\boldsymbol{y},\cdot)-T_g m}^2+\frac{\alpha}{2}\normc{m}^2.
$$
The Tikhonov solution then reads:
$$
m_{v,\alpha}(\boldsymbol{y},\cdot)=(T_g^*T_g+\alpha I)^{-1}T_g^*m_{\boldsymbol{u}}(\boldsymbol{y},\cdot).
$$
It is worth noticing that, thanks to Parseval's identity, we may also regard  \eqref{tikhonov-reg-norm-eq} as resulting
from the minimization of the functional
$$
m\mapsto
\frac{1}{2}\normc{\hat{m}_{\boldsymbol{u}}(\boldsymbol{y},\cdot)-\hat{g}\cdot\hat{m}}^2+
\frac{\alpha}{2}\normc{\hat{m}}^2.
$$
Here, $\hat{m}_{\boldsymbol{u}}(\boldsymbol{y},\cdot)$ denotes the Fourier transform of $m_{\boldsymbol{u}}(\boldsymbol{y},\cdot)$ with respect to the time variable. 
The zero-order Tikhonov penalty assigns the same weight to each frequency, but its effect on the reconstructed trace depends on $|\hat g(\nu)|$. Mollification instead uses a frequency-dependent penalty and seeks to reconstruct a convolution-smoothed version of the unknown trace.

One could say that
mollification focuses on performing partial deconvolution, considering that total deconvolution is ill-posed.
Let's choose an integrable function $\varphi$ with a unit integral, which can be viewed as the spreading of a point
mass, and whose support may be compact or not. Consider the family $(\varphi_\beta)_{\beta\in\segoc{0}{1}}$ defined by
$$
\varphi_\beta(t)=
\frac{1}{\beta}\varphi\left(\frac{t}{\beta}\right).
$$
The family $(\varphi_\beta)_\beta$ is called an approximation of the identity, and a classical approximation result states
that a function $u$ in the Lebesgue space $L^p(\Re)$ is the limit of the functions $\varphi_\beta \ast u$ as $\beta$
tends to zero, for any $p$ in the interval $\segco{1}{\infty}$. 
One could say that the family $(\varphi_\beta)$ approximates the Dirac distribution.\\

{
Among the many possible choices of approximation of the identity, we adopt throughout this work the Gaussian mollifier
\begin{eqnarray*}
\varphi_\beta(t)= \frac{1}{\beta\sqrt{2\pi}} \exp\left(-\frac{t^2}{2\beta^2}\right), \qquad \beta>0,
\end{eqnarray*}
which is smooth, positive, normalized, and therefore an approximation of the identity in the sense recalled above.}\\

Now, if we seek to reconstruct $\varphi_\beta \ast m_{\boldsymbol{v}}(\boldsymbol{y},\cdot)$, it seems
natural to minimize the functional 
$$
m\mapsto\frac{1}{2}\normc{C_\beta m_{\boldsymbol{u}}(\boldsymbol{y},\cdot)-T_g m}^2+
\frac{1}{2}\normc{(I-C_\beta)m}^2,
$$
in which $C_\beta$ denotes the operator of convolution by $\varphi_\beta$.
As a matter of fact, the function $(I-C_\beta)m$ can be interpreted as the high-frequency component of
the function $m$, which needs to be penalized if we aim to reconstruct $C_\beta m_{\boldsymbol{u}}(\boldsymbol{y},\cdot)$.
Moreover, since our aim is to reconstruct $C_\beta m_{\boldsymbol{u}}(\boldsymbol{y},\cdot)$ and not $m_{\boldsymbol{u}}(\boldsymbol{y},\cdot)$, it is only natural to replace the data $m_{\boldsymbol{u}}(\boldsymbol{y},\cdot)$
by $C_\beta m_{\boldsymbol{u}}(\boldsymbol{y},\cdot)$, since
$$
T_g C_\beta m_{\boldsymbol{v}}(\boldsymbol{y},\cdot)=
C_\beta T_g m_{\boldsymbol{v}}(\boldsymbol{y},\cdot)\approx
C_\beta m_{\boldsymbol{u}}(\boldsymbol{y},\cdot).
$$
Recall indeed that convolution operators do commute.
The parameter  $\beta$ appears here as the regularization parameter.
The unique minimizer of the above function is explicitly given by
\begin{eqnarray}\label{eq:ec_normal}
  m_{v,\beta}(\boldsymbol{y},\cdot)=
\big(T_g^*T_g+(I-C_\beta)^*(I-C_\beta)\big)^{-1}
T_g^*   C_\beta m_{\boldsymbol{u}}(\boldsymbol{y},\cdot).  
\end{eqnarray}

{

Before proceeding, we establish two technical results that justify the well-posedness of the minimization problem \eqref{eq:ec_normal} and the stability of the resulting filter. We first fix the notation used throughout this section.

\textbf{Fourier convention.}
For $f \in L^1(\mathbb{R}) \cap L^2(\mathbb{R})$, we define the Fourier transform and its inverse by
$$
\widehat{f}(\omega) =\int_{\mathbb{R}} f(t)e^{-i\omega t}\,dt,\qquad f(t)=\frac{1}{2\pi} \int_{\mathbb{R}} \widehat{f}(\omega)e^{i\omega t} d\omega.
$$

With this convention, Plancherel's identity reads
$$
\|f\|_{L^2}^2 = \frac{1}{2\pi} \|\widehat{f}\|_{L^2}^2,
$$
and the Fourier transform extends to a unitary (up to the factor $(2\pi)^{-1/2}$) isomorphism of $L^2(\mathbb{R})$ onto itself.

Recall that $T_g$ is the convolution operator with kernel $g$, and $C_\beta$ is the convolution operator with the Gaussian mollifier
$\varphi_\beta$. In the Fourier domain, they act as multiplication operators:
$$
\widehat{T_g m}(\omega)= \widehat{g}(\omega)\widehat{m}(\omega),\qquad \widehat{C_\beta m}(\omega)= \widehat{\varphi_\beta}(\omega)\widehat{m}(\omega),
$$
for every $m \in L^2(\mathbb{R})$. Since the Gaussian mollifier is real and even, $\widehat{\varphi_\beta}$ is real-valued and satisfies
$ 0 < \widehat{\varphi_\beta}(\omega) \leq 1 $
for every $\omega \in \mathbb{R}$, with $\widehat{\varphi_\beta}(0)=1$.
We also recall that the adjoint of $T_g$ on $L^2(\mathbb{R})$ has symbol $\overline{\widehat{g}(\omega)}$, and that $C_\beta$
is self-adjoint.

Throughout the analysis of this section, we denote by $d_\beta$ the function
$$
d_\beta(\omega) := |\widehat{g}(\omega)|^2 + |1-\widehat{\varphi_\beta}(\omega)|^2, \qquad \omega \in \mathbb{R}.$$

This function is precisely the symbol of the operator
$$ T_g^*T_g + (I-C_\beta)^*(I-C_\beta) $$
appearing in  \eqref{eq:ec_normal}, and it governs both the well-posedness of the minimization problem and the stability of the reconstruction.

Throughout this section, we assume that $ g \in L^1(\mathbb{R}),\hspace{0.2cm} \widehat{g}(0) \neq 0,$
and that $\beta>0$ is fixed. 
Under these assumptions, the following two results hold: a lower bound on the denominator $d_\beta$ (Lemma \ref{lem:essinf}), and the well-posedness of the regularized problem together with a stability estimate for the reconstruction operator (Proposition 	\ref{prop:wellposed}).

\begin{lemma}[Lower bound on the denominator]\label{lem:essinf}
Let $g\in L^1(\mathbb{R})$ with $\widehat g(0)\neq 0$, and set $\gamma_0:=|\widehat g(0)|>0$. Let $\omega_0>0$ be such that $|\widehat g(\omega)|\geqslant\gamma_0/2$ for all $|\omega|\leqslant\omega_0$. Then, for every fixed $\beta>0$, 
$$
  \operatorname*{ess\,inf}_{\omega\in\mathbb{R}} d_\beta(\omega)
  \;\geqslant\; c_\beta \;:=\;
  \min\Big\{\tfrac{\gamma_0^{\,2}}{4},\;
            \big(1-e^{-\beta^2\omega_0^2/2}\big)^{2}\Big\}\;>\;0 .
$$
\end{lemma}

\begin{proposition}[Well-posedness of the regularized problem]\label{prop:wellposed}
Let $g\in L^1(\mathbb{R})$ with $\widehat g(0)\neq 0$ and let $\beta>0$ be fixed.
Then, for every $m_{\boldsymbol{u}}\in L^2(\mathbb{R})$, the functional
\[
  J_\beta(m;m_{\boldsymbol{u}})\;=\;\tfrac12\big\|C_\beta m_{\boldsymbol{u}}-T_g m\big\|_{L^2}^2
              \;+\;\tfrac12\big\|(I-C_\beta)m\big\|_{L^2}^2
\]
is strongly convex with modulus $c_\beta$, bounded below and coercive on
$L^2(\mathbb{R})$, and therefore admits a unique minimizer $m_{\boldsymbol{v}}^{\beta}$,
characterized by
\[
  \widehat{m_{\boldsymbol{v}}^{\beta}}(\omega)\;=\;\Phi_\beta(\omega)\,
  \widehat{m_{\boldsymbol{u}}}(\omega),
  \qquad
  \Phi_\beta(\omega)\;=\;
  \frac{\overline{\widehat g(\omega)}\,\widehat\varphi_\beta(\omega)}
       {d_\beta(\omega)} .
\]
Moreover $\Phi_\beta\in L^\infty(\mathbb{R})$, with
\[
  \|\Phi_\beta\|_\infty\;\leqslant\;\Lambda_\beta\;:=\;
  \max\left\{\frac{2}{\gamma_0}\,,\;
             \frac{1}{2\big(1-e^{-\beta^2\omega_0^2/2}\big)}\right\}\;<\;\infty .
\]
The constant $\Lambda_\beta$ satisfies the explicit bound
\begin{eqnarray*}
 \Lambda_\beta\;\leqslant\;\frac{2}{\gamma_0}\;+  \frac{e}{(e-1)\,\omega_0^{2}}\cdot\frac{1}{\beta^{2}},  \qquad 0<\beta\leqslant\frac{\sqrt{2}}{\omega_0},
\end{eqnarray*}
 
so that $\Lambda_\beta$ grows at most like $\beta^{-2}$ as $\beta\to0^{+}$.
Finally, the multiplier operator $\mathcal{F}^{-1}\Phi_\beta\mathcal{F}$ is
bounded on $L^2(\mathbb{R})$ and
\[
  \big\|\mathcal{F}^{-1}\Phi_\beta\mathcal{F}\big\|_{L^2\to L^2}
  \;=\;\|\Phi_\beta\|_{L^\infty}\;\leqslant\;\Lambda_\beta .
\]
\end{proposition}
Note that $\widehat\varphi_\beta(0)=1$, so that $\Phi_\beta(0)=\overline{\widehat g(0)}/|\widehat g(0)|^{2}=1/\widehat g(0)$: the continuous filter does not annihilate the zero frequency.

With this theoretical foundation in place, we now compare the mollification filter with the classical Tikhonov filter and highlight their structural differences. The proofs of Lemma \ref{lem:essinf} and Proposition \ref{prop:wellposed} are given in Appendix \ref{app:proofs}.
}

It is worth noting that, although the functional to be minimized is quadratic, our approach does not fall into what is sometimes called the {\sl generalized Tikhonov regularization}. The reason is that the parameter  $\beta$ cannot be interpreted as a
{\sl weight} arbitrating the relative importance of regularization compared to the fitting term. The convergence
analysis of mollification is therefore radically different from that concerning the generalized Tikhonov regularization.
{Both methods considered in this paragraph, namely Tikhonov and mollification, define the regularized solution in the form $F^{-1}\big[\Phi\big]Fm_u$, where the function $\Phi$ mixes, in frequency variable, the convolution kernel $g$ and a certain idea of what the
filtering should be to restore stability, in other words,to regularize.
The following table displays, for both methods, the functional to be minimized and the
corresponding function $\Phi$.}
\medskip

\begin{table}[h!]\label{tabla}
\begin{center}
\begin{tabular}{|c||c|c|}
  \hline
&\vphantom{\Big|}Functional to be minimized & $\Phi$\\
  \hline
  \hline
Tikhonov
&\begin{minipage}{7cm}\center\vspace{1.5ex}
 $\displaystyle\frac{1}{2}\norm{m_{\boldsymbol{u}}(\boldsymbol{y},\cdot)-g\ast m}^2+\frac{\alpha}{2}\norm{m}^2$
\vspace{1.5ex}\end{minipage}
&\begin{minipage}{2.6cm}\center
	$\displaystyle\frac{\overline{\hat g}}{\mod{\hat g}^2+\alpha}$
	\end{minipage}
\\
  \hline
Mollification
&\begin{minipage}{7cm}\center\vspace{1.5ex}
 $\displaystyle\frac{1}{2}\norm{\varphi_\beta\ast m_{\boldsymbol{u}}(\boldsymbol{y},\cdot)-g\ast m}^2+\frac{1}{2}\norm{m-\varphi_\beta\ast m}^2$
 \vspace{1.5ex}\end{minipage}
&\begin{minipage}{3cm}\center
 $\displaystyle\frac{\overline{\hat g}\hat\varphi_\beta}{\mod{\hat g}^2+\mod{1-\hat\varphi_\beta}^2}$
 \end{minipage}
\\
  \hline
\end{tabular}
\label{filters}
\end{center}
\end{table}


From a practical standpoint, it is essential to achieve the best possible compromise between adequacy (in the
convolution equation) and the stability of the approximate solution obtained. Therefore, we need to provide ourselves
with tools to assess this compromise, including a criterion for evaluating stability.
On denoting by $\delta m_{\boldsymbol{v}}$ the reconstruction error due to the error $\delta m_u$ on the data, we readily see that
$$
\norm{\delta m_{\boldsymbol{v}}}\leq \norm{F^{-1}[\Phi]F}\norm{\delta m_u}=
\norm{\Phi}_\infty\norm{\delta m_u}.
$$
Here, $\norm{\Phi}_\infty$ is the lowest upper bound for the {\sl error amplification ratio} $\norm{\delta m_{\boldsymbol{v}}}/\norm{\delta m_u}$. It can therefore be used as a measure of instability.
{ This indicator provides a practical criterion to monitor the stability of each method as the regularization parameter varies; it is reported for both methods in Section  \ref{numerical}.}

\newcommand{\wt}{\boldsymbol{\tilde{w}}}
\newcommand{\vv}{\boldsymbol{v}}
\newcommand{\uu}{\boldsymbol{u}}
\newcommand{\xx}{\boldsymbol{x}}

\section{Implementation}\label{implementation}

The numerical procedure consists of three stages, summarized in Algorithm \ref{alg:str}. First, synthetic boundary observations $m_{\boldsymbol{u}}(\boldsymbol{y},t)$ are generated by solving the forward elastic problem  \eqref{5.4} on a finite computational domain (Subsection  \ref{sec:FP}). Second, the deconvolution equation \eqref{3.8} is solved by the mollification strategy of Section \ref{Mollification}, which yields the regularized auxiliary trace $m_{\boldsymbol{v},\beta}(\boldsymbol{y},t)$. Third, the backward problem  \eqref{3.9} is solved with $m_{\boldsymbol{v},\beta}$, multiplied by the temporal cut-off $\phi_\varepsilon$, as Dirichlet data, and the spatial source is reconstructed as $\widetilde{\boldsymbol f}_h=\rho\,\widetilde w_h(\cdot,0)$ (Subsection \ref{sec:BP}).

\subsection{Forward problem}\label{sec:FP}
The computational domain $\Omega$ is finite, whereas physically the wave propagation takes place in an unbounded domain. If a standard boundary condition is imposed, such as Dirichlet ($\uu=0$) or Neumann, the waves arriving at $\partial\Omega$ are artificially reflected back into the interior, thereby contaminating the signal. To circumvent this issue, we introduce a first-order absorbing boundary condition (ABC) designed to absorb outgoing waves and mimic an unbounded medium. The forward problem then reads
\begin{equation}\label{5.4}
\left\{
\begin{aligned}
\rho\, \partial_t^2 \uu - \nabla \cdot \underline{\underline{\sigma}}(\uu) &= g(t)\,\boldsymbol{f}(\xx) && \text{in } \Omega\times(0,T),\\
\rho\, B\, \partial_t \uu + \underline{\underline{\sigma}}(\uu)\cdot \boldsymbol{n} &= 0 && \text{on } \partial\Omega\times(0,T),\\
\uu(\xx,0) &= 0 && \text{in } \Omega,\\
\partial_t \uu(\xx,0) &= 0 && \text{in } \Omega.
\end{aligned}
\right.
\end{equation}
The term $\underline{\underline{\sigma}}(\uu)\cdot\boldsymbol{n}$ represents the traction exerted by the medium on the boundary, which physically corresponds to the energy leaving the domain, while $\rho\, B\, \partial_t \uu$ acts as an artificial damping on $\partial\Omega$. The condition
\[
\underline{\underline{\sigma}}(\uu)\cdot \boldsymbol{n} = -\rho\, B\, \partial_t \uu
\]
expresses that the outgoing traction is balanced by a boundary damping term, where $B$ is the impedance matrix, symmetric and positive definite, defined as
\[
B :=
\begin{pmatrix}
c_P\, n_1^2 + c_S\, n_2^2 & (c_P - c_S)\,n_1 n_2 \\
(c_P - c_S)\,n_1 n_2 & c_P\, n_2^2 + c_S\, n_1^2
\end{pmatrix},
\]
with $n_1, n_2$ the components of the outward unit normal $\boldsymbol{n}$, and $c_P, c_S$ the compressional and shear wave speeds:
\[
c_P = \sqrt{\frac{\lambda + 2\mu}{\rho}},\qquad c_S = \sqrt{\frac{\mu}{\rho}}.
\]
Let $\mathbf{H}=(H^1(\Omega))^2$. The weak formulation of \eqref{5.4} reads as follows: for all $t \in (0,T)$, find $\uu(\cdot,t)\in \mathbf{H}$ such that
\begin{equation}\label{weak}
\int_{\Omega} \rho\, \partial_t^2 \uu\cdot\vv 
+\int_{\Omega} \underline{\underline{\sigma}}(\uu): \nabla \vv 
+\int_{\partial \Omega} \rho\, B\, \partial_t \uu\cdot \vv
= \int_{\Omega} g(t)\,\boldsymbol{f}(\xx)\cdot\vv,
\end{equation}
for all $\vv\in \mathbf{H}$, supplemented by the initial conditions $\uu(\cdot,0)=0$ and $\partial_t\uu(\cdot,0)=0$. The boundary term in \eqref{weak} arises naturally from integration by parts, where the trace $\underline{\underline{\sigma}}(\uu)\cdot\boldsymbol{n}$ on $\partial\Omega$ has been replaced by $-\rho\, B\, \partial_t\uu$ via the absorbing boundary condition.\\\\
Let $\mathbf{H}_h \subset \mathbf{H}$ be a finite-dimensional subspace associated with a conforming finite element discretization of $\Omega$ with $N_h$ degrees of freedom. We denote by $\uu_h(t) \in \mathbf{H}_h$ the finite element approximation of the solution $\uu(t) \in \mathbf{H}$. The function $\uu_h$ is sought in the form
\[
\uu_h(\xx,t)=\sum_{i=1}^{N_h} U_i(t)\phi_i(\xx),
\]
where $\{\phi_i\}_{i=1}^{N_h}$ is a basis of $\mathbf{H}_h$ and $\{U_i(t)\}$ are time-dependent coefficients. The semi-discrete problem is then obtained by restricting the weak formulation to the discrete space $\mathbf{H}_h$, that is, by requiring the variational equation to hold for all test functions in $\mathbf{H}_h$.\\
We test \eqref{weak} with $\vv=\phi_j$ for $j=1,\ldots,N_h$, and each term yields
\begin{align*}
\int_{\Omega} \rho\, \partial_{t}^2  \uu_h \cdot \phi_j &= \sum_{i=1}^{N_h} \ddot{U}_i(t)\int_{\Omega}\rho \left( \phi_i \cdot\phi_j\right)  = (\mathbf{M}\ddot{\mathbf{U}})_j,\\
\int_{\partial \Omega}\rho\, B\, \partial_t \uu_h\cdot \phi_j& = \sum_{i=1}^{N_h} \dot{U}_i(t) \int_{\partial\Omega} \rho\, (B \phi_i)\cdot\phi_j = (\mathbf{C}\dot{\mathbf{U}})_j,\\
\int_{\Omega} \underline{\underline{ \sigma}}(\uu_h):\nabla\phi_j &=   \sum_{i=1}^{N_h}  U_i(t)\int_\Omega \underline{\underline{\sigma}}(\phi_i):\nabla \phi_j = (\mathbf{K}\mathbf{U})_j,\\
\int_{\Omega}g(t)\, \boldsymbol{f}\cdot\phi_j &= g(t)\int_{\Omega}\boldsymbol{f}\cdot \phi_j = g(t)\,\mathbf{F}_j,
\end{align*}
where the new damping matrix is defined by
\[
\mathbf{C}_{ij} := \int_{\partial\Omega}\rho\,(B\phi_i)\cdot\phi_j,\qquad i,j=1,\ldots,N_h.
\]
We thus obtain the semi-discrete system
\begin{equation*}
\mathbf{M}\ddot{\mathbf{U}}(t)+\mathbf{C}\dot{\mathbf{U}}(t)+\mathbf{K}\mathbf{U}(t)=g(t)\,\mathbf{F}.
\end{equation*}
Here, $\mathbf{U}(t)=\left(U_1(t),U_2(t),\ldots,U_{N_h}(t) \right)^{\top}$.\\

For the time discretization, let $N_T\in\mathbb{N}$, $\Delta t=T/N_T$, $t_n=n\Delta t$ and $\mathbf{U}^n\approx\mathbf{U}(t_n)$. Replacing $\ddot{\mathbf U}(t_n)$ and $\dot{\mathbf U}(t_n)$ by the central differences $(\mathbf U^{n+1}-2\mathbf U^n+\mathbf U^{n-1})/\Delta t^2$ and $(\mathbf U^{n+1}-\mathbf U^{n-1})/(2\Delta t)$ gives

\begin{equation}\label{5.7}
\left(\mathbf{M} + \tfrac{\Delta t}{2}\mathbf{C}\right) \mathbf{U}^{n+1}
= 2\mathbf{M}\, \mathbf{U}^{n} - \mathbf{M}\, \mathbf{U}^{n-1} - (\Delta t)^2 \mathbf{K}\, \mathbf{U}^n + \tfrac{\Delta t}{2}\mathbf{C}\, \mathbf{U}^{n-1} + (\Delta t)^2 g(t_n)\, \mathbf{F}.
\end{equation}

The initial conditions $\uu(\cdot,0)=0$ and $\partial_t\uu(\cdot,0)=0$ translate, at the discrete level, into
\[
\mathbf{U}^0 = 0,\qquad \frac{\mathbf{U}^1 - \mathbf{U}^{-1}}{2\Delta t} = 0
\;\Longrightarrow\; \mathbf{U}^1 = \mathbf{U}^{-1}.
\]
Applying \eqref{5.7} with $n=0$ and substituting $\mathbf{U}^0=0$ and $\mathbf{U}^{-1}=\mathbf{U}^1$ yields
\[
2\mathbf{M}\,\mathbf{U}^1 = (\Delta t)^2\, g(0)\, \mathbf{F}
\;\Longrightarrow\;
\mathbf{U}^1 = \tfrac{(\Delta t)^2}{2}\, g(0)\, \mathbf{M}^{-1}\mathbf{F}.
\]
In the typical case where the source $g$ has compact support strictly contained in $(0,T)$, one has $g(0)=0$ and therefore $\mathbf{U}^1=0$. The remaining time levels $\mathbf{U}^{n+1}$, for $n=1,2,\ldots,N_T-1$, are then computed recursively from \eqref{5.7}.

Since the central difference scheme \eqref{5.7} is explicit in the stiffness term, it is only conditionally stable. The time step must therefore satisfy a Courant–Friedrichs–Lewy (CFL) condition that links the temporal and spatial discretizations through the largest characteristic speed of the elastic system, namely
\[
\Delta t \;\leq\; C_{\text{CFL}}\,\frac{h_{\min}}{c_P},
\]
where $h_{\min}$ denotes the minimum mesh size and $c_P=\sqrt{(\lambda+2\mu)/\rho}$ is the compressional (P-wave) speed, which controls the fastest information propagation in the medium. The constant $C_{\text{CFL}}\in(0,1]$ depends on the choice of finite element basis, the polynomial order, and on whether a lumped mass matrix is employed; for piecewise linear elements in two dimensions it is typically taken of order $1/\sqrt{2}$. The damping matrix $\mathbf{C}$ associated with the absorbing boundary condition, being symmetric positive semi-definite and treated semi-implicitly in \eqref{5.7} through the operator $\mathbf{M}+\tfrac{\Delta t}{2}\mathbf{C}$, does not introduce a more stringent restriction. In our implementation, $\Delta t$ is chosen so as to safely satisfy this bound.

\subsection{Mollifier-Based Implementation}\label{sec:mollimpl}

We now describe the practical implementation of the mollification approach introduced in Section  \ref{Mollification}, which provides a regularized solution of the deconvolution equation  \eqref{3.8} arising from the STR method. In our case, the regularized trace $m_{\boldsymbol{v}}^{\beta}$ is computed as	 
\begin{equation}\label{5.5}
   \widehat{m_{\boldsymbol{v}}^{\beta}}(\boldsymbol{y},\omega) \;=\; \Phi_{\mathrm{moll}}(\omega)\,\widehat{m_{\boldsymbol{u}}}(\boldsymbol{y},\omega),
   \qquad
   \Phi_{\mathrm{moll}}(\omega) \;=\; \frac{\overline{\hat{g}(\omega)}\,\hat{\varphi}_\beta(\omega)}{|\hat{g}(\omega)|^2 + |1 - \hat{\varphi}_\beta(\omega)|^2}.
\end{equation}

\paragraph{Choice of the mollifier.}

{As introduced in Section \ref{Mollification}, we use the Gaussian mollifier
\begin{equation}\label{molligausiano}
   \varphi_\beta(t) \;=\; \frac{1}{\beta\sqrt{2\pi}}\exp\!\left(-\frac{t^2}{2\beta^2}\right),\qquad \beta>0,
\end{equation}}
This choice is also natural from the implementation standpoint: the Fourier transform of $\varphi_\beta$ is itself Gaussian,
\[
   \hat{\varphi}_\beta(\omega) = \exp\!\left(-\tfrac{\beta^2\omega^2}{2}\right),
\]
strictly positive and exponentially decaying. The denominator of \eqref{5.5} is bounded away from zero uniformly in $\omega$ by Lemma \ref{lem:essinf}, and the high-frequency content of the data is automatically attenuated by the factor $\hat{\varphi}_\beta$ in the numerator.

Substituting \eqref{molligausiano} into \eqref{5.5}, the operator $\mathcal{A}_0(m_{\boldsymbol{u}},g)$, which solves  \eqref{3.8} and enters the boundary condition of  \eqref{3.9}, is replaced by its regularized version
\begin{equation}\label{eq:A0-mollifier}
   \mathcal{A}_{0,\beta}(m_{\boldsymbol{u}},g)(\boldsymbol{y},t)
   \;=\; \mathcal{F}^{-1}\!\left\{\frac{\overline{\hat{g}(\omega)}\,\hat{\varphi}_\beta(\omega)}{|\hat{g}(\omega)|^2 + |1 - \hat{\varphi}_\beta(\omega)|^2}\,\widehat{m_{\boldsymbol{u}}}(\boldsymbol{y},\omega)\right\}(t).
\end{equation}

For each receiver $\boldsymbol{y}\in\partial\Omega_h$, the operator \eqref{eq:A0-mollifier} is evaluated by discrete Fourier transform on the uniform time grid $\{t_n\}_{n=0}^{N_T}$ already used for the time-marching schemes of Sections  \ref{sec:FP} and  \ref{sec:BP}. Specifically, we compute $\widehat{m_{\boldsymbol{u}}}(\boldsymbol{y},\cdot)$ and $\hat{g}$ via FFT, multiply pointwise by the precomputed filter $\Phi_{\mathrm{moll}}$, and apply the inverse FFT to obtain $m_{v,\beta}(\boldsymbol{y},\cdot)$. \\\\

{
\paragraph{What the discrete transform computes.} Three objects must be distinguished. First, the causal Volterra convolution on
the observation window, 
$$ 
  (T_g m)(t)=\int_{0}^{t} g(t-s)\,m(s)\,ds ,\qquad t\in(0,T).
$$
Second, its discretization: extending $g$ and $m$ by zero outside $[0,T]$ and sampling on the uniform grid $t_n=n\Delta t$, $n=0,\dots,N_T$, with $\Delta t=T/N_T$, the causal quadrature
$$
  (T_g m)(t_n)\;\approx\;\Delta t\sum_{k=0}^{n} g(t_k)\,m(t_{n-k})
$$
is exactly the \emph{linear} discrete convolution of the two sequences of length $N_t:=N_T+1$. Third, the DFT computes a \emph{circular} convolution of length $N_{\mathrm{fft}}$, which agrees with the linear one on the first $N_t$ samples if and only if $N_{\mathrm{fft}}\geqslant 2N_t-1$. We therefore pad both sequences with zeros up to $N_{\mathrm{fft}}=2^{\lceil\log_{2}(2N_t)\rceil}$, evaluate the filter on the padded grid, and discard the samples of index larger than $N_t-1$.

The symbol of $g$ is normalized as
\[
  \widehat g_k=\Delta t\,\big(\mathrm{FFT}\,g\big)_k ,
\]
the Riemann sum of $\int_{\mathbb{R}}g(t)e^{-i\omega_k t}\,dt$ at the angular frequencies $\omega_k$ returned by the FFT on the padded grid; this is consistent with the Fourier convention fixed in Section \ref{Mollification}, and without the factor $\Delta t$ the two terms of the denominator of $\Phi_{\mathrm{moll}}$ would no longer be commensurate. The filter is applied as $\widehat{m_{\boldsymbol{v}}^{\beta}}=\Phi_{\mathrm{moll}}\,\widehat{m_{\boldsymbol{u}}}$ coefficient by coefficient, for every $k$ including $k=0$, and $m_{\boldsymbol{u}}$ is used as measured, without removing its temporal mean. Since $\hat\varphi_\beta(0)=1$, the formula gives $\Phi_{\mathrm{moll},0}=\overline{\widehat g_0}/|\widehat g_0|^{2}=1/\widehat g_0$, in agreement with the continuous filter, which does not annihilate the zero frequency; the value is well defined because $\widehat g_0=\Delta t\sum_{n=0}^{N_T}g(t_n)>0$ for the three nonnegative profiles of Section  \ref{numerical}.



\begin{remark}[Verification of the padding rule]\label{rem:padding-test}
The identification of the padded FFT convolution with the direct causal sum was checked numerically: for $g=g_1$ and a synthetic trace that has not decayed at $t=T$, the two agree to machine precision, whereas the same computation without padding, that is with
$N_{\mathrm{fft}}=N_t$, produces a discrepancy located in the first samples and caused by the wrap-around of the tail. This is the reason for the padding rule stated above, and it matters because in two dimensions the boundary trace has not decayed to zero at $t=T$.
\end{remark}

{Although $\beta$ plays the role of a regularization parameter in the sense that it controls the trade-off between fidelity and stability, its meaning differs from that of the constant $c_0$ associated with Tikhonov regularization: $\beta$ is not a weight arbitrating between two competing terms of a functional, but rather the width of the mollifier and hence the resolution at which $m_v$ is reconstructed.}\\

\subsection{Backward problem \eqref{3.9}} \label{sec:BP}

{

\paragraph{Weak formulation via lifting.}
We consider the backward elastic problem with prescribed Dirichlet data on the whole boundary,
\[
\boldsymbol b(\boldsymbol y,t)=m_{\boldsymbol v}^{\beta}(\boldsymbol y,t)\,\phi_\varepsilon(t),
\]
where $m_{\boldsymbol v}^{\beta}$ denotes the regularized auxiliary trace obtained by deconvolution and $\phi_\varepsilon$ is the cut-off of  \eqref{3.9}. Assume
\[
\boldsymbol b\in C^2\bigl([0,T];H^{1/2}(\partial\Omega)^2\bigr),
\qquad
\boldsymbol b(\cdot,T)=0,
\qquad
\partial_t\boldsymbol b(\cdot,T)=0.
\]
Let
\[
E:H^{1/2}(\partial\Omega)^2\longrightarrow H^1(\Omega)^2,
\qquad
\gamma(E\psi)=\psi,
\]
be a bounded linear, time-independent right inverse of the trace operator $\gamma$. Writing
\[
\widetilde w(\cdot,t)=z(\cdot,t)+E\boldsymbol b(\cdot,t),
\qquad
z(\cdot,t)\in H_0^1(\Omega)^2,
\]
and defining
\[
a(u,v):=\int_\Omega\underline{\underline{\sigma}}(u):\nabla v\,d\boldsymbol x,
\]
we obtain
\begin{equation}\label{eq:lifting-weak}
\left\langle\rho\,\partial_t^2 z,v\right\rangle_{H^{-1}(\Omega)^2,H_0^1(\Omega)^2}+a(z,v)
=-\bigl(\rho\,E(\partial_t^2\boldsymbol b),v\bigr)_{L^2(\Omega)^2}-a(E\boldsymbol b,v),
\end{equation}
for all $v\in H_0^1(\Omega)^2$, with
\[
z(\cdot,T)=0,\qquad\partial_t z(\cdot,T)=0.
\]
Thus, the nonhomogeneous Dirichlet data enter through interior forcing terms generated by the lifting. No boundary traction term is introduced, since $\boldsymbol b$ is prescribed as a Dirichlet trace. Moreover, the backward problem has Dirichlet data on the whole boundary, so the absorbing boundary operator used in the forward problem does not appear here.

\paragraph{Block formulation.}
Let $\mathbf{H}_h\subset\mathbf{H}$ be the finite element space of Subsection  \ref{sec:FP} (continuous $\mathbb P_1$ elements), with basis $\{\boldsymbol\phi_i\}_{i=1}^{N_h}$, and write
\[
\widetilde w_h(\boldsymbol x,t)=\sum_{i=1}^{N_h}W_i(t)\boldsymbol\phi_i(\boldsymbol x).
\]
Partition the degrees of freedom into interior and boundary sets, $I$ and $\partial$, and write
\[
W=\begin{pmatrix}W_I\\W_\partial\end{pmatrix},
\qquad
\mathbf M=\begin{pmatrix}M_{II}&M_{I\partial}\\M_{\partial I}&M_{\partial\partial}\end{pmatrix},
\qquad
\mathbf K=\begin{pmatrix}K_{II}&K_{I\partial}\\K_{\partial I}&K_{\partial\partial}\end{pmatrix},
\]
where
\[
M_{ij}=\int_\Omega\rho\,\boldsymbol\phi_i\cdot\boldsymbol\phi_j\,d\boldsymbol x,
\qquad
K_{ij}=\int_\Omega\underline{\underline{\sigma}}(\boldsymbol\phi_i):\nabla\boldsymbol\phi_j\,d\boldsymbol x.
\]
The boundary degrees of freedom are prescribed by
\[
W_\partial(t)=\mathbf b_h(t),
\]
where $\mathbf b_h$ is the finite element representation of the boundary datum $\boldsymbol b$. Testing with functions whose boundary degrees of freedom vanish gives
\begin{equation}\label{eq:block-semidiscrete}
M_{II}\ddot W_I(t)+K_{II}W_I(t)=-M_{I\partial}\ddot W_\partial(t)-K_{I\partial}W_\partial(t).
\end{equation}
The boundary block is therefore prescribed and is not solved as an independent dynamical equation. The implementation uses the consistent mass matrix, and the coupling term $M_{I\partial}\ddot W_\partial$ is retained.

\paragraph{Time discretization.}
With $t_n=n\Delta t$, $\Delta t=T/N_T$, and
\[
\ddot W(t_n)\approx\frac{W^{n+1}-2W^n+W^{n-1}}{\Delta t^2},
\]
substitution into  \eqref{eq:block-semidiscrete} and solving for the unknown interior vector at the previous time level gives
\begin{equation}\label{eq:backward-update}
\begin{aligned}
M_{II}W_I^{n-1}={}&M_{II}\bigl(2W_I^n-W_I^{n+1}\bigr)-\Delta t^2\bigl(K_{II}W_I^n+K_{I\partial}W_\partial^n\bigr)\\
&\quad-M_{I\partial}\bigl(W_\partial^{n-1}-2W_\partial^n+W_\partial^{n+1}\bigr),
\end{aligned}
\end{equation}
for $n=N_T,\ldots,1$, with $W_\partial^n=\mathbf b_h^n$ prescribed at every time level. The same matrix $M_{II}$ is used at each step, so its factorization can be reused. In the implementation, the equivalent full finite element system is solved with the Dirichlet values imposed strongly on the boundary degrees of freedom.

\paragraph{Time direction, terminal data, and cut-off.}
The recursion \eqref{eq:backward-update} is evaluated directly from $t=T$ towards $t=0$; no reversed time variable is introduced. At step $n$, the prescribed boundary value is
\[
\mathbf b_h^{n-1}=m_{\boldsymbol v,h}^{\beta}(t_{n-1})\,\phi_\varepsilon(t_{n-1}),
\]
with the physical time index unchanged. The computation is initialized with
\[
W^{N_T}=0,\qquad W^{N_T+1}=0,
\]
and the recurrence is then applied for $n=N_T,N_T-1,\ldots,1$.

The temporal cut-off is chosen as
\[
\phi_\varepsilon(t)=\eta\!\left(\frac{T-t}{\varepsilon}\right),
\]
where
\[
\eta(s)=\frac{\psi(s)}{\psi(s)+\psi(1-s)},
\qquad
\psi(s)=\begin{cases}e^{-1/s},&s>0,\\0,&s\leqslant0.\end{cases}
\]
Hence
\[
\phi_\varepsilon(T)=0,\qquad\partial_t^k\phi_\varepsilon(T)=0\quad\text{for all }k\geqslant1,
\]
so that the boundary datum is compatible with the terminal conditions of the continuous backward problem. The cut-off width is $\varepsilon=3\Delta t=1.5\times10^{-2}$, so that the transition spans three time steps; all the experiments reported below use the same time step. The cut-off is applied only after the deconvolution and therefore does not modify the mollification filter.

Finally, after the backward propagation reaches $t=0$, the spatial source is reconstructed as
\[
\widetilde{\boldsymbol f}_h=\rho\,\widetilde w_h(\cdot,0).
\]}}

\subsection{Algorithm}\label{Section5.4}
\begin{algorithm}[H]
\caption{STR with mollifier regularization for elasticity}
\label{alg:str}
\begin{algorithmic}[1]
\State \textbf{Input:} $\mathbf f(\mathbf x)$, $g(t)$, parameters $\rho,\mu,\lambda$, mesh, $T$, $N_T$, $\beta$, $\varepsilon$
\State \textbf{Output:} $\widetilde{\mathbf f}(\mathbf x)$
\Statex
\State \textit{// Phase 1: Forward problem}
\State Initialize $\mathbf u^{0},\mathbf u^{-1}\gets 0$
\For{$n=0,1,\dots,N_T-1$}
  \State $g_n\gets g(t_n)$
  \State Solve leapfrog: $\mathbf u^{n+1}$ from $\mathbf u^{n},\mathbf u^{n-1}$
  \State Store $U^{n+1}_{\partial\Omega}\gets \mathbf u^{n+1}|_{\partial\Omega}$
\EndFor
\State Compute $\mathbf m_u^{n}\gets \partial_t U^{n}_{\partial\Omega}$ via centered differences, $n=0,\dots,N_T$
\Statex
\State \textit{// Phase 2: Deconvolution (in $t$, for every receiver and component)}
\State Zero-pad $\mathbf m_u$ and $\big(g(t_n)\big)_{n=0}^{N_T}$ to length $N_{\rm fft}=2^{\lceil\log_2(2N_t)\rceil}$ \Comment{no mean removal}
\State $\widehat{\mathbf m}_u\gets \mathrm{FFT}(\mathbf m_u)$,\quad $\widehat g\gets \Delta t\,\mathrm{FFT}\big(g(t_n)\big)$
\State $\hat\varphi_\beta(\omega_k)\gets \exp(-\beta^2\omega_k^2/2)$
\State $\Phi_{\mathrm{moll},k}\gets \dfrac{\overline{\widehat g_k}\,\hat\varphi_\beta(\omega_k)}{|\widehat g_k|^2+|1-\hat\varphi_\beta(\omega_k)|^2}$,\quad $k=0,\dots,N_{\rm fft}-1$ \Comment{$\Phi_{\mathrm{moll},0}=1/\widehat g_0$}
\State $\mathbf m_{v,\beta}\gets$ first $N_t$ samples of $\operatorname{Re}\,\mathrm{IFFT}(\Phi_{\mathrm{moll}}\cdot\widehat{\mathbf m}_u)$
\Statex
\State \textit{// Phase 3: Backward problem}
\State Initialize $\tilde{\mathbf w}^{N_T},\tilde{\mathbf w}^{N_T+1}\gets 0$
\For{$i=N_T,N_T-1,\dots,1$}
  \State Dirichlet BC: $\tilde{\mathbf w}^{i-1}|_{\partial\Omega}=\mathbf m_{v,\beta}^{i-1}\,\phi_\varepsilon(t_{i-1})$
  \State Solve reverse leapfrog for $\tilde{\mathbf w}^{i-1}$
\EndFor
\State $\widetilde{\mathbf f}(\mathbf x)\gets\rho\,\tilde{\mathbf w}^{0}(\mathbf x)$; \Return $\widetilde{\mathbf f}$
\end{algorithmic}
\end{algorithm}
\newcommand{\epb}{\varepsilon_{\beta}(\omega)}
\newcommand{\Rr}{\mathbb{R}}
\newcommand{\om}{\omega}
\newcommand{\vbf}{\widehat{\varphi_{\beta}}(\omega)}
\newcommand{\gf}{\widehat{g}(\omega)}
\newcommand{\mv}{\widehat{m_{\boldsymbol{v}}}}
\newcommand{\mvb}{\widehat{m_{\boldsymbol{v}}^{\beta}}}
\newcommand{\Kb}{\mathcal{K}_{\beta}(\om)}
\newcommand{\vbs}{\widehat{\varphi}_{\beta}}
\newcommand{\Kbs}{\mathcal{K}_\beta}
\section{Error analysis}\label{sec6}
Let $g\in L^1(\R)$ and $m_{\boldsymbol v}\in L^2(\R)$. The convolution operator
\begin{equation*}
T_g : L^2(\R) \to L^2(\R), \qquad (T_g m)(t) := (g \ast m)(t) = \int_\R g(t-\tau)\, m(\tau)\, d\tau,
\end{equation*}
is well defined and continuous. In the STR context, the inverse problem consists of recovering $m_{\boldsymbol v}$ from the exact data
\begin{equation}
m_u = T_g m_{\boldsymbol v} = g \ast m_{\boldsymbol v}. \label{exactos}
\end{equation}

\begin{remark}\label{rem:continuo-discreto}
The analysis below concerns the continuous operator $T_g$ on
$L^2(\Rr)$. The FFT implementation on the finite window $(0,T)$
retains the form of the filter and the bias--noise amplification
decomposition for the associated circulant problem, but continuous
consistency does not imply consistency for the finite-window algorithm.
On a fixed FFT grid, if all discrete convolution coefficients are
nonzero, the filter tends as $\beta\to0^+$ to the inverse of the
circulant convolution. If a nonzero-frequency coefficient vanishes,
that mode is not recoverable; if the zero-frequency coefficient
vanishes, the formula is undefined there without a separate convention.
Sufficient zero-padding prevents circular aliasing in the direct linear
convolution of the padded sequences, but padding the observed data does
not recover the unobserved part of the convolution beyond $T$.
A fully discrete error analysis is left for future work.
\end{remark}

For a first analysis, let us consider the following hypotheses, consistent with the nature of our problem\\

\begin{hypothesis}\label{hipo1}
Let $g\in L^1(\Rr)$ and suppose that $|\widehat g(\omega)|\geq g_0$
for $|\omega|\leq\omega_g$, for some $g_0,\omega_g>0$.
\end{hypothesis}

By continuity of $\widehat g$, Hypothesis \ref{hipo1} is equivalent to $\widehat g(0)\ne0$, that is,
\[
\int_\Rr g(t)\,dt\neq 0.
\]

\begin{hypothesis}\label{hipo2} $m_v \in H^s(\Rr)$ for some $s\in (0, \infty)$, with norm
\begin{eqnarray*}
       \|m_v\|_{H^s}^2 :=\frac{1}{2\pi}\int_{\Rr} (1+|\om|^2)^s|\mv(\om)|^2 d \om
\end{eqnarray*}

For the main results, we take $s\in[1,4]$, defining
\begin{eqnarray*}
M_k:=\|m_v^{(k)}\|_{L^2}=\left(\frac{1}{2\pi}\int_\Rr |\om|^{2k}|\mv(\om)|^2d\om\right)^{1/2}
\end{eqnarray*}
\end{hypothesis}

By Section  \eqref{Mollification}, we know that
\begin{eqnarray*}
\mvb(\om) = \Phi_{\beta}(\om)\widehat{m}_u(\om)
\end{eqnarray*}
where
\begin{eqnarray*}
\Phi_{\beta}(\om)= \frac{\overline{\hat{g}}(\om)\vbf }{|\gf|^2+|1-\vbf|^2}
\end{eqnarray*}

We also know that $\widehat{m}_u(\om)=\mv(\om)\gf$, therefore
\begin{eqnarray*}
 \mvb(\om)=\Phi_\beta (\om)\gf\mv(\om)= \Kb \mv(\om)
\end{eqnarray*}
where
\begin{eqnarray}\label{kbeta}
 \Kb=\Phi_\beta (\om)\gf = \frac{|\gf|^2\vbf }{|\gf|^2+|1-\vbf|^2}
\end{eqnarray}

\begin{lemma}\label{lema3}
For every $\om\in \Rr$, the following statements hold:
 \begin{itemize}
     \item[i)] $0\leq \Kb\leq 1$
     \item[ii)]
     \begin{eqnarray}\label{la15}
     1-\Kb=(1-\vbf )\frac{|\gf|^2+ (1-\vbf)}{|\gf|^2+ (1-\vbf)^2}
     \end{eqnarray}
     \item[iii)]
     \begin{eqnarray}\label{la16}
      1-\Kb = \underbrace{(1-\vbf)}_{principal\hspace{0.2cm} term}+\underbrace{\frac{\vbf(1-\vbf)^2}{|\gf|^2+ (1-\vbf)^2}}_{\varepsilon_{\beta}(\om),\hspace{0.2cm} variational\hspace{0.2cm} correction}
     \end{eqnarray}
 \end{itemize}
\end{lemma}
\begin{proof}
\begin{itemize}
    \item[i)]
    \begin{eqnarray*}
      0\leq \vbf\leq 1, \mbox{and}\hspace{0.3cm} 0\leq  \frac{|(\gf)|^2}{|\gf|^2+|1-\vbf|^2}\leq 1,
    \end{eqnarray*} so 
    \begin{eqnarray*}
        0\leq  \frac{|(\gf)|^2\vbf }{|\gf|^2+|1-\vbf|^2}=\Kb\leq 1
    \end{eqnarray*}
 \item[ii)] we call $a:=\vbf$, $b=|\gf|$, $c=1-a\geq 0$, then, we have
 \begin{eqnarray*}
  1-\Kb&=& 1-\frac{ab^2}{b^2+c^2}=\frac{b^2+c^2-b^2a}{b^2+c^2}=\frac{b^2(1-a)+c^2}{b^2+c^2}=\frac{b^2c+c^2}{b^2+c^2}=\frac{c(b^2+c)}{b^2+c^2}\\
  &=& (1-\vbf )\frac{|\gf|^2+ (1-\vbf)}{|\gf|^2+ (1-\vbf)^2}
 \end{eqnarray*}
\item[iii)] 
 \begin{eqnarray*}
   1-\Kb &=& \frac{c(b^2+c)}{b^2+c^2}=c \frac{b^2+c^2+c-c^2}{b^2+c^2}=c \left( 1+\frac{c(1-c)}{b^2+c^2} \right)=c+ \frac{c^2(1-c)}{b^2+c^2}\\
   &=& c+\frac{(1-a)^2a}{b^2+(1-a)^2}= (1-\vbf)+\frac{(1-\vbf)^2\vbf}{|\gf|^2+(1-\vbf)^2}
 \end{eqnarray*}
\end{itemize}
\end{proof}
We can note that every term in $\varepsilon_\beta$ is positive, therefore, $\varepsilon_\beta>0$

\begin{proposition}\label{prop1}
    Under hypotheses \eqref{hipo1} and \eqref{hipo2} , and exact data \eqref{exactos}, it holds
  \begin{eqnarray}
   \|m_v-m_v^\beta\|_{L^2}  \leq \underbrace{\|m_v-\varphi_{\beta} *m_v\|_{L^2}}_{\tau_1(\beta)}+\underbrace{ \|\varphi_{\beta} *m_v-m_v^\beta\|_{L^2}}_{\tau_2(\beta)}
  \end{eqnarray}
\end{proposition}
\begin{proof}
By the triangle inequality
\end{proof}
In the following subsections, we will estimate $\tau_1(\beta)$ y $\tau_2(\beta)$

\subsection{$\tau_1(\beta)$ estimation}
\begin{lemma}\label{basico}
For all $y>0$, we have
$(1-\exp(-y))^2\leq \frac{y}{2}$.
\end{lemma}
\begin{proof}
Let $G(y):=\dfrac{y}{2}-\bigl(1-e^{-y}\bigr)^{2}$, so that $G(0)=0$. Differentiating and
setting $s:=e^{-y}\in(0,1]$,
\[
  G'(y)=\frac12-2\bigl(1-e^{-y}\bigr)e^{-y}
       =\frac12-2s+2s^{2}
       =2\Bigl(s-\frac12\Bigr)^{2}\;\geq\;0 .
\]
Hence $G$ is nondecreasing on $[0,\infty)$ and $G(y)\geq G(0)=0$ for all $y\geq 0$.
\end{proof}

\begin{lemma}\label{lema5}
 For $\beta>0$ it holds
 \begin{eqnarray}\label{la19}
     \sup_{\om\neq 0} \frac{1-\exp(-\beta^2\om ^2/2)}{|\om|}\leq \frac{\beta}{2}
 \end{eqnarray}
\end{lemma}
\begin{proof}
 Let $\om \neq 0$ and suppose that $y=\beta^2\om ^2/2$, then $|\om|= \sqrt{2y}/\beta$ and
 \begin{eqnarray*}
     1-\exp(-\beta^2\om^2/2)&=&1-\exp(-y),\\
     \left(\frac{1-\exp(-\beta^2\om^2/2)}{|\om|}\right)^2
     &=&
     \left(\frac{(1-\exp(-y))\beta}{\sqrt{2y}}\right)^2
     =
     \frac{\beta^2}{2y}(1-\exp(-y))^2.
 \end{eqnarray*}
Now, by Lemma \eqref{basico},
\begin{eqnarray*}
\left(\frac{1-\exp(-\beta^2\om^2/2)}{|\om|}\right)^2
\leq
\frac{\beta^2}{2y}\left(\frac{y}{2}\right)
=
\frac{\beta^2}{4},
\end{eqnarray*}
then 
\begin{eqnarray*}
 \frac{1-\exp(-\beta^2\om^2/2)}{|\om|}\leq \frac{\beta}{2}   
\end{eqnarray*}
and taking the supremum over $\om\neq 0$ gives \eqref{la19}.
\end{proof}

\begin{theorem}\label{teo67}
Under hypotheses \eqref{hipo1} and \eqref{hipo2} with $m_v \in H ^1(\Rr)$, that is, $m'_v\in L^2(\Rr)$ with $\|m_v'\|_{L^2}=M_1$, we have 
\begin{eqnarray*}
    \tau_1(\beta)=\|m_v-\varphi_\beta*m_v\|_{L^2}\leq \frac{1}{2}M_1\beta
\end{eqnarray*}
\end{theorem}

\begin{proof}
By Plancherel 
\begin{eqnarray*}
\tau_1(\beta)&=&\frac{1}{\sqrt{2\pi}}\|\mv -\vbs \mv\|_{L^2}=\frac{1}{\sqrt{2\pi}}\|\mv(1-\vbs)\|_{L^2}=\frac{1}{\sqrt{2\pi}}\|\mv\left(1-\exp\left(-\beta^2\om^2/2\right)\right)\|_{L^2}\\
&=&\frac{1}{\sqrt{2\pi}}\left\|i\om \mv\frac{1-\exp\left(-\beta^2 \om^2/2\right)}{i\om}\right\|_{L^2}\leq \frac{1}{\sqrt{2\pi}}\|\widehat{m_v'}\|_{L^2}\sup_{|\om|\neq 0} \left|\frac{1-\exp\left(-\beta^2 \om^2/2\right)}{i\om} \right|\\
&\leq&  M_1\frac{\beta}{2}
\end{eqnarray*}
\end{proof}

\subsection{$\tau_2(\beta)$ estimation}

By Lemma \eqref{lema3} part \textit{(iii)} we have
\begin{eqnarray*}
   (\vbs-\Kbs)\mv=\varepsilon_\beta \mv
\end{eqnarray*}
and moreover, we know that $\mvb=\Kbs\mv$, so
\begin{eqnarray*}
 \widehat{\varphi_\beta *m_v}-\mvb=(\vbs-\Kbs)\mv=\varepsilon_\beta \mv  
\end{eqnarray*}

then by Plancherel
\begin{eqnarray}\label{la22}
\tau_2(\beta)^2=\|\varphi_\beta*m_v-m_v^\beta\|_{L^2}^2=\frac{1}{2\pi}\|\varepsilon_{\beta}\mv\|_{L^2}^2=\frac{1}{2\pi}\int_{\mathbb{R}}|\epb|^2|\mv(\om)|^2d\om.
\end{eqnarray}

We now analyze the term $\epb$.

\begin{lemma}\label{lema7}
For all $\om \in \mathbb{R}$ the following holds:
\begin{itemize}
    \item[i)] $|\epb|\leq 1$
    \item[ii)] If $|\om|\leq \om_g$ (by \eqref{hipo1}), then 
    \begin{eqnarray*}
        |\epb|\leq \frac{(1-\vbf)^2}{g_0^2}\leq \frac{\beta ^4\om ^4}{4g_0^2}
    \end{eqnarray*}
\end{itemize}
\end{lemma}
\begin{proof}
\begin{itemize}
    \item[i)] Since $0\leq \vbf\leq 1$ and $\displaystyle{0\leq \frac{(1-\vbf)^2}{|\gf|^2+|1-\vbf|^2}\leq 1}$, we deduce that $\epb\leq 1$, in the case of $1-\vbf=0$ we obtain $\epb=0$
    \item[ii)] For $|\om|\leq \om_g$ since $|\gf|\geq g_0>0$ we obtain $|\gf|^2+(1-\vbf)^2\geq g_0^2$, and using $\vbf\leq 1 $
    \begin{eqnarray*}
        \epb= \vbf\frac{(1-\vbf)^2}{|\gf|^2+(1-\vbf)^2}\leq \frac{(1-\vbf)^2}{g_0^2}.
    \end{eqnarray*}
 Now, since $1-e^{-x}\leq x$ for every $x\geq 0$, taking $x=\beta^2\om^2/2$ we deduce that
   \begin{eqnarray*}
    0\leq 1-\vbf &=&1-\exp(-\beta^2\om^2/2)\leq \frac{\beta^2\om^2}{2}\\
    (1-\vbf)^2&\leq& \frac{\beta^4\om^4}{4}
  \end{eqnarray*}
then \begin{eqnarray*}
    0\leq\epb\leq \frac{\beta^4\om^4}{4 g_0^2}
\end{eqnarray*}
\end{itemize}
\end{proof}

\newcommand{\piw}{\Pi_{>\omega_g}}
\begin{definition}
We define the spectral projector

$$\piw:L^2(\mathbb R)\to L^2(\mathbb R)$$
by

$$ \widehat{\piw f}(\om) = \mathbf 1_{\{|\om|>\om_g\}}
\,\hat f(\om),$$

where $\mathbf 1_E$ denotes the indicator function of the set $E$.

Equivalently,

$$ \|\piw m_v\|_{L^2}^2=\frac{1}{2\pi}\int_{|\om|>\om_g} |\mv(\om)|^2\,d\om.$$

This quantity measures precisely the spectral energy of $m_v$ outside the region where the symbol $\hat g$ remains uniformly invertible.
\end{definition}

\begin{theorem}\label{teo610}
Under Hypotheses \ref{hipo1} and \ref{hipo2}, and additionally assuming that
$m_v\in H^4(\mathbb{R})$ with $M_4=\|m_v^{(4)}\|_{L^2}<\infty$:
\begin{eqnarray}
\tau_2(\beta)\leq \frac{\beta^4}{4 g_0^2}M_4+\left\|\piw m_v\right\|_{L^2}
\end{eqnarray}
\end{theorem}

\begin{proof}
Partitioning $\mathbb{R}$ into two frequency bands
\begin{eqnarray*}
\om_l := \{|\om|\leq \om_g\}, \hspace{0.5cm} \om_h:=\{|\om|\geq \om_g \},
\end{eqnarray*}
and write 
\begin{eqnarray}\label{la610}
\tau_2(\beta)^2= \frac{1}{2\pi}\int_{\om_l}|\epb|^2|\mv|^2 d\om +\frac{1}{2\pi}\int_{\om_h}|\epb|^2|\mv|^2 d\om:=I_l+I_h.
\end{eqnarray}

\begin{itemize}
    \item Estimate of $I_l$. By part \textit{(ii)} of Lemma \eqref{lema7} 
  \begin{eqnarray*}
  I_l\leq \frac{1}{2\pi}\int_{\omega_l} \frac{\beta^8\om^8}{16 g_0^4}|\mv(\om)|^2d\om \leq  \frac{\beta^8}{16 g_0^4}\cdot\frac{1}{2\pi}\int_{\mathbb{R}}|\om|^8 |\mv|^2d\om
    \end{eqnarray*}
    
by the identity $\widehat{m_v^{(4)}}(\om)=(i\om)^4\mv(\om)=\om^4 \mv(\om)$ and Plancherel:
\begin{eqnarray*}
   \frac{1}{2\pi}\int_{\mathbb{R}} |\om|^8 |\mv|^2d\om =\|m_v^{(4)}\|_{L^2}^2=M_4^2
\end{eqnarray*}
then 
\begin{eqnarray}\label{la611}
 I_l\leq   \frac{\beta^8}{16 g_0^4}M_4^2   
\end{eqnarray}
\item Estimate of $I_h$. By \textit{(i)} of Lemma \eqref{lema7}
\begin{eqnarray}\label{la612}
    I_h\leq \frac{1}{2\pi}\int_{\omega_h} |\mv(\om)|^2d\om =\left\|\piw m_v\right\|_{L^2}^2
\end{eqnarray}
\end{itemize}
replacing \eqref{la611}, \eqref{la612} in \eqref{la610} and using $\sqrt{a+b}\leq \sqrt{a}+\sqrt{b}$:
\begin{eqnarray*}
    \tau_2(\beta)=\sqrt{I_l+I_h}\leq \sqrt{I_l}+\sqrt{I_h}\leq \frac{\beta^4M_4}{4 g_0^2}+\left\|\piw m_v\right\|_{L^2}
\end{eqnarray*}

\end{proof}

This estimate separates the low-frequency variational correction from the
spectral tail. At fixed $\omega_g$, the tail term is independent of $\beta$,
so the estimate does not yield a global convergence rate.

\begin{theorem}\label{principal}
 Under Hypotheses \eqref{hipo1} and \eqref{hipo2}, assuming $m_v \in H^4(\Rr)$ with $M_1=\|m_v'\|_{L^2}$ and $M_4=\|m_v^{(4)}\|_{L^2}$, it holds for all $\beta >0$:
 \begin{eqnarray}
    \|m_v-m_{\boldsymbol{v}}^{\beta}\|_{L^2}\leq \frac{1}{2}M_1\beta +\frac{\beta^4 M_4}{4 g_0^2}+\left\|\piw m_{\boldsymbol{v}}\right\|_{L^2}
 \end{eqnarray}
\end{theorem}

\begin{proof}
Using Proposition \eqref{prop1}, Theorem \eqref{teo67} and Theorem \eqref{teo610}.
    
\end{proof}

\medskip
The three terms isolate the distinct error mechanisms: the mollification bias $\tfrac12 M_1\beta$, the variational correction $\tfrac{\beta^4}{4g_0^2}M_4$, and the tail energy $\|\Pi_{>\omega_g}m_{\boldsymbol{v}}\|_{L^2}$ of $m_{\boldsymbol{v}}$ beyond the band where $\hat g$ is uniformly invertible. The last term is independent of $\beta$ and reflects the fixed partition at $\omega_g$; it is not a genuine obstruction to convergence, as established in Theorem  \ref{consistencia_asintotica} below.

On the fixed band $|\omega|\leq\omega_g$, the inequality
$|\omega|^4\leq\omega_g^3|\omega|$ allows us to use only
$m_{\boldsymbol v}\in H^1(\mathbb R)$. Indeed, the same Plancherel
estimate bounds the norm of the low-frequency variational correction by
\[
  \frac{\beta^4\omega_g^3}{4g_0^2}
  \|m_{\boldsymbol v}'\|_{L^2}.
\]
Thus the displayed fixed-band error bound also holds for $H^1$ traces
with $\omega_g^3 M_1$ in place of $M_4$; this does not remove the
spectral tail or imply a rate for the total error.

\subsection{Asymptotic consistency via dominated convergence}

Theorem \ref{principal} establishes an explicit and useful bound for the choice of the parameter $\beta$, but it presents a fixed floor $\|\piw m_{\boldsymbol{v}}\|_{L^2}$ that does not vanish as $\beta \to 0^+$. This is due to the suboptimality of the spectral partition at fixed $\omega_g$: in fact, as $\beta$ decreases, the effective band where the filter $R_\beta$ approximates the identity grows and progressively covers all frequencies where $\hat g \ne 0$. In this subsection we show, via a dominated convergence argument (DCT), that the method is indeed consistent in the asymptotic sense, under even weaker assumptions than those of the quantitative theorem (it suffices that $m_{\boldsymbol{v}} \in L^2$).

The following lemma gives a sufficient condition for injectivity.
\begin{lemma}\label{ceros}
If $g\in L^1(\Rr)$ is nonzero and compactly supported, the set
$$
Z_g := \{\omega \in \R : \hat g(\omega) = 0\}
$$
is at most countable and, in particular, has Lebesgue measure zero.
\end{lemma}

\begin{proof}
By compact support, $\widehat g$ extends to an entire function. It is not identically zero by uniqueness of the Fourier transform. The identity theorem therefore implies that its real zeros are isolated and hence at most countable.
\end{proof}

\begin{lemma}\label{Rpuntual}
Assume $g\in L^1(\Rr)$ and $\widehat g(0)\ne0$. For each $\omega$ such that $\widehat g(\omega)\ne0$,
\begin{equation}
\lim_{\beta \to 0^+} \Kb = 1,
\qquad
\text{equivalently,}
\qquad
\lim_{\beta \to 0^+}\bigl(1 -\Kb \bigr) = 0.
\end{equation}
\end{lemma}

\begin{proof}
Fix such an $\om$, so that $|\gf|^2 > 0$. As $\beta \to 0^+$:
$$
\vbf = e^{-\beta^2 \omega^2 / 2} \longrightarrow e^0 = 1,
$$
hence $1 - \vbf \to 0$ and therefore $(1 - \vbf)^2 \to 0$. Since $|\gf|^2 > 0$ does not depend on $\beta$, by continuity of the quotient:
\begin{eqnarray*}
\Kb = \frac{|\gf|^2\, \vbf}{|\hat g(\omega)|^2 + (1 - \vbf)^2}
\longrightarrow 
\frac{|\gf|^2 \cdot 1}{|\gf|^2 + 0}
= 1.
\end{eqnarray*}
\end{proof}

\begin{theorem}
\label{consistencia_asintotica}
Assume $g\in L^1(\mathbb R)$, $\widehat g(0)\ne0$, and $\widehat g\ne0$ almost everywhere. For exact data \eqref{exactos} and any $m_{\boldsymbol v}\in L^2(\mathbb R)$, we have
\begin{equation}
\lim_{\beta \to 0^+} \|m_{\boldsymbol{v}} - m_{\boldsymbol{v}}^{\beta}\|_{L^2} = 0.
\end{equation}
\end{theorem}

\begin{proof}
By Plancherel and the representation $\widehat{m_{\boldsymbol{v}}^{\beta}}(\om) =\Kb \mv(\om)$ 
\begin{equation}
\|m_{\boldsymbol{v}} - m_{\boldsymbol{v}}^{\beta}\|_{L^2}^2=\frac{1}{2\pi}\int_{\mathbb{R}} |1 - \Kb|^2\, |\mv(\om)|^2\, d\om.\label{eq:DCT_norm}
\end{equation}

Define
$$
h_\beta(\omega) := |1 - \Kb|^2\, |\mv(\om)|^2,
\qquad
H(\omega) := |\mv(\om)|^2.
$$
We verify the three hypotheses of the Lebesgue dominated convergence theorem:

\medskip
\emph{(i) Pointwise convergence.} By Lemma \ref{Rpuntual}, $1 - \Kb \to 0$ for a.e.\ $\om \in \mathbb{R}$. Since $z \mapsto |z|^2 \cdot |\mv(\om)|^2$ is continuous for each fixed $\om$, it follows that
$$
h_\beta(\om) \longrightarrow 0 \quad \text{for a.e.}\ \om \in \mathbb{R}.
$$

\medskip
\emph{(ii) Uniform domination.} By Lemma \ref{lema3}\,(i), $\Kb \in [0, 1]$ for all $\om \in \mathbb{R} $ and all $\beta > 0$, hence $|1 - \Kb| \leq 1$. Consequently,
$$
h_\beta(\omega)
=
|1 -\Kb|^2\, |\mv(\om)|^2 \leq 1 \cdot |\mv(\om)|^2
=
H(\om),$$
uniformly in $\beta > 0$.

\medskip
\emph{(iii) Integrability of the dominating function.} Since $m_{\boldsymbol{v}} \in L^2(\mathbb{R})$, by Plancherel:
$$
\frac{1}{2\pi}\int_{\mathbb{R}} H(\om)\, d\om
=
\frac{1}{2\pi}\int_{\mathbb{R}} |\mv(\om)|^2\, d\om
= \|m_{\boldsymbol{v}}\|_{L^2}^2 < \infty.
$$

\medskip
By the Lebesgue dominated convergence theorem, we may interchange limit and integral:
\begin{eqnarray*}
\lim_{\beta\to 0^+} \int_{\mathbb{R}} h_\beta(\om)\, d\om
= \int_{\mathbb{R}} \lim_{\beta\to 0^+} h_\beta(\om)\, d\om
= \int_{\mathbb{R}} 0\, d\om =0.
\end{eqnarray*}
That is, $\|m_{\boldsymbol{v}} - m_{\boldsymbol{v}}^{\beta}\|_{L^2}^2 \to 0$, and taking square roots concludes the proof.
\end{proof}

If $\widehat g(0)\ne0$ but $T_g$ is not injective, the multiplier
$\mathcal K_\beta(\omega)$ still tends pointwise to
$\mathbf 1_{\{\widehat g\ne0\}}(\omega)$: it vanishes at every zero of
$\widehat g$. By the same dominated convergence argument, the exact-data
reconstruction then converges to the orthogonal projection of
$m_{\boldsymbol v}$ onto $(\ker T_g)^\perp$.

{
\subsection{Regularization with noisy data}\label{sec:noisy}

Write $R_\beta:=\mathcal F^{-1}\Phi_\beta\mathcal F$ for the reconstruction operator of Proposition  \ref{prop:wellposed}, so that $m_v^\beta=R_\beta m_{\boldsymbol u}$, and let $\mathcal K_\beta:=R_\beta T_g$ be the exact-data response operator, whose multiplier is the function $\mathcal{K}_\beta(\omega)$ of  \eqref{kbeta}. By Proposition  \ref{prop:wellposed}, $R_\beta$ is bounded on $L^2(\mathbb R)$ with $\|R_\beta\|=\|\Phi_\beta\|_\infty\leq\Lambda_\beta$ for each fixed $\beta>0$.

Let $m_{\boldsymbol u}=T_g m_{\boldsymbol v}$ be the exact data and let $m_{\boldsymbol u}^\delta$ be measured data satisfying
$\|m_{\boldsymbol u}^\delta-m_{\boldsymbol u}\|_{L^2}\leq\delta$. We write $m_{\boldsymbol v}^{\beta,\delta}:=R_\beta m_{\boldsymbol u}^\delta$.

\begin{proposition}[Bias--amplification decomposition]\label{prop:bias-amp} 
For every $\beta>0$ and every $m_{\boldsymbol u}^\delta\in L^2(\mathbb R)$,
\[
  m_{\boldsymbol v}^{\beta,\delta}-m_{\boldsymbol v}
  \;=\;(\mathcal K_\beta-I)\,m_{\boldsymbol v}
  \;+\;R_\beta\big(m_{\boldsymbol u}^\delta-m_{\boldsymbol u}\big),
\]
and consequently
\[
  \big\|m_{\boldsymbol v}^{\beta,\delta}-m_{\boldsymbol v}\big\|_{L^2}
  \;\leq\;\underbrace{\big\|(\mathcal K_\beta-I)m_{\boldsymbol v}\big\|_{L^2}}_{\text{approximation bias}}
  \;+\;\underbrace{\delta\,\|\Phi_\beta\|_\infty}_{\text{noise amplification}} .
\]
\end{proposition}

\begin{proof}
Since $m_{\boldsymbol u}=T_gm_{\boldsymbol v}$ and $R_\beta$ is linear,
$R_\beta m_{\boldsymbol u}^\delta-m_{\boldsymbol v}
 =(R_\beta T_g-I)m_{\boldsymbol v}+R_\beta(m_{\boldsymbol u}^\delta-m_{\boldsymbol u})$.
The estimate follows from the triangle inequality and
$\|R_\beta\|=\|\Phi_\beta\|_\infty$.
\end{proof}

Under Hypotheses  \ref{hipo1} and  \ref{hipo2} the first term is controlled by Theorem \ref{principal}; under injectivity, with no trace regularity beyond $m_{\boldsymbol v}\in L^2(\mathbb R)$ it tends to zero by Theorem  \ref{consistencia_asintotica}. The second term is explicit. This decomposition is the organizing principle of the analysis: the two terms move in opposite directions as $\beta$ varies,
and their balance is what the calibration curves of Section \ref{numerical} display.

\begin{theorem}[Convergence for noisy data]\label{teo:noisy}
Assume $g\in L^1(\mathbb R)$, $\widehat g(0)\ne0$, and $\widehat g\ne0$ almost everywhere. Let $m_{\boldsymbol v}\in L^2(\mathbb R)$ and
$m_{\boldsymbol u}=T_gm_{\boldsymbol v}$. Let $\delta\mapsto\beta(\delta)$ be a parameter choice
satisfying
\[
  \beta(\delta)\longrightarrow 0
  \qquad\text{and}\qquad
  \delta\,\big\|\Phi_{\beta(\delta)}\big\|_\infty\longrightarrow 0
  \qquad (\delta\to0^+).
\]
Then, for every family $(m_{\boldsymbol u}^\delta)_{\delta>0}$ with
$\|m_{\boldsymbol u}^\delta-m_{\boldsymbol u}\|_{L^2}\leq\delta$,
\[
  R_{\beta(\delta)}m_{\boldsymbol u}^\delta\longrightarrow m_{\boldsymbol v}
  \quad\text{in } L^2(\mathbb R)\quad (\delta\to0^+).
\]
In particular $(R_\beta)_{\beta>0}$, together with such a parameter choice, is a regularization method for the deconvolution problem  \eqref{deconvolution-problem}.
\end{theorem}

\begin{proof}
By Proposition  \ref{prop:bias-amp},
$\|R_{\beta(\delta)}m_{\boldsymbol u}^\delta-m_{\boldsymbol v}\|_{L^2}
 \leq\|(\mathcal K_{\beta(\delta)}-I)m_{\boldsymbol v}\|_{L^2}
 +\delta\|\Phi_{\beta(\delta)}\|_\infty$.
The second term vanishes by hypothesis. For the first, $\beta(\delta)\to0$ and Theorem \ref{consistencia_asintotica} give
$\|(\mathcal K_\beta-I)m_{\boldsymbol v}\|_{L^2}\to0$ as $\beta\to0^+$ for every
$m_{\boldsymbol v}\in L^2(\mathbb R)$.
\end{proof}

\begin{corollary}\label{cor:choice}
Under the assumptions of Proposition  \ref{prop:wellposed}, the choice $\beta(\delta)=\delta^{\,p}$ with $0<p<\tfrac12$ satisfies both conditions of Theorem \ref{teo:noisy}.
\end{corollary}

\begin{proof}
Proposition  \ref{prop:wellposed} gives $\|\Phi_\beta\|_\infty\leq\Lambda_\beta\leq 
 \tfrac{2}{\gamma_0}+\tfrac{e}{(e-1)\omega_0^{2}}\beta^{-2}$ for $0<\beta\leq\sqrt2/\omega_0$, whence $\delta\|\Phi_{\delta^p}\|_\infty=O(\delta^{1-2p})\to0$ when $p<\tfrac12$, while 
$\delta^{p}\to0$.
\end{proof}

This choice ensures convergence but does not give a rate for the total error, since the bound in Theorem~\ref{principal} retains a $\beta$-independent tail term.

\begin{remark}[The noise level in the experiments]\label{rem:delta-discrete}
Throughout this remark $\|x\|_{2,h}:=\big(\Delta t\sum_n |x_n|^2\big)^{1/2}$ denotes the discrete norm consistent with $L^2(0,T)$, and $\operatorname{rms}(x)$ the root mean square of the samples of $x$. In Section \ref{numerical} the perturbed data are generated as
$m_{\boldsymbol u}^\delta=m_{\boldsymbol u}+\boldsymbol\xi$, where the entries of $\boldsymbol\xi$ are i.i.d.\ centred Gaussian with standard deviation $\sigma=\eta\operatorname{rms}(m_{\boldsymbol u})$ and $\eta$ is the nominal noise level. Then
\[
  \mathbb E\,\|\boldsymbol\xi\|_{2,h}^{2}
  \;=\;\eta^{2}\,\|m_{\boldsymbol u}\|_{2,h}^{2},
\]
Thus $\eta$ is the relative root-mean-square noise level in the discrete
experiments. For a particular realization, the relative noise level
$\|\boldsymbol\xi\|_{2,h}/\|m_{\boldsymbol u}\|_{2,h}$ can exceed $\eta$.
Consequently, $\eta\|m_{\boldsymbol u}\|_{2,h}$ is not a deterministic upper
bound on the noise norm and should not be identified with $\delta$ in
Theorem~\ref{teo:noisy}, which concerns the continuous problem on
$L^2(\mathbb R)$.
\end{remark}
\begin{remark}[On the parameter choice used in the experiments]\label{rem:oracle}
Theorem~\ref{teo:noisy} gives sufficient conditions for an a priori
parameter choice based on a deterministic noise bound. In
Section~\ref{numerical}, the parameter is instead selected by minimizing
the reconstruction error against the known exact source over the tested
parameter values. This oracle choice compares the methods under the
stated calibration protocol; it does not provide a parameter-choice
rule for data with an unknown source.
\end{remark}

}

\section{Numerical examples}\label{numerical}

In this section we report the numerical experiments that assess the proposed mollification strategy. Subsection \ref{verficacion} verifies the backward solver in isolation, on a manufactured solution, so that the errors reported afterwards can be attributed to the deconvolution step. Subsection \ref{la7.1} compares mollification with Tikhonov regularization under ideal measurement conditions for the three temporal profiles introduced below. Subsection \ref{sec:verif} verifies the bias bound of Section  \ref{sec6} directly at the level of the deconvolved boundary trace. Subsection \ref{sec:noise} tests the robustness of the method under additive Gaussian noise.\\

We employ the finite elements method (FEM) considering a source supported in a subdomain 
$\Omega = (-L, L) \times (-L, L) $\\
In the following experiments, we consider regular grids composed of squares (2D). Let us denote by $\partial \Omega_h$ the nodes of the numerical mesh over $\partial \Omega$. The geophones are located at each nodal point of $\partial \Omega_h$ for the experiments with measurements over the entire boundary, and at each point of a set $\Gamma_h \subset \partial \Omega_h$ for experiments with partial data. The measurements are processed with the regularized operator $\mathcal{A}_{0,\beta}$ defined in \eqref{eq:A0-mollifier}.\\
We generate elastic waves by considering different sources of the form $\boldsymbol{f}(\xx)g(t)$. In most of these experiments, we consider three time-source terms given by
\[
g_1(t)=\frac{g_s(t)}{\|g_s\|_\infty}, \qquad
g_2(t)=\mathbf{1}_{[0,\,0.4]}(t), \qquad
g_3(t)=
\begin{cases}
5t, & t\in[0,\,0.2),\\
1, & t\in[0.2,\,0.3),\\
4-10t, & t\in[0.3,\,0.4),\\
0, & t\geqslant 0.4,
\end{cases}
\]

where $g_s(t)=\exp\left(1-12^2(t-0.2)^2\right)$.

\begin{figure}[htbp]
    \centering
    \includegraphics[width=1\linewidth]{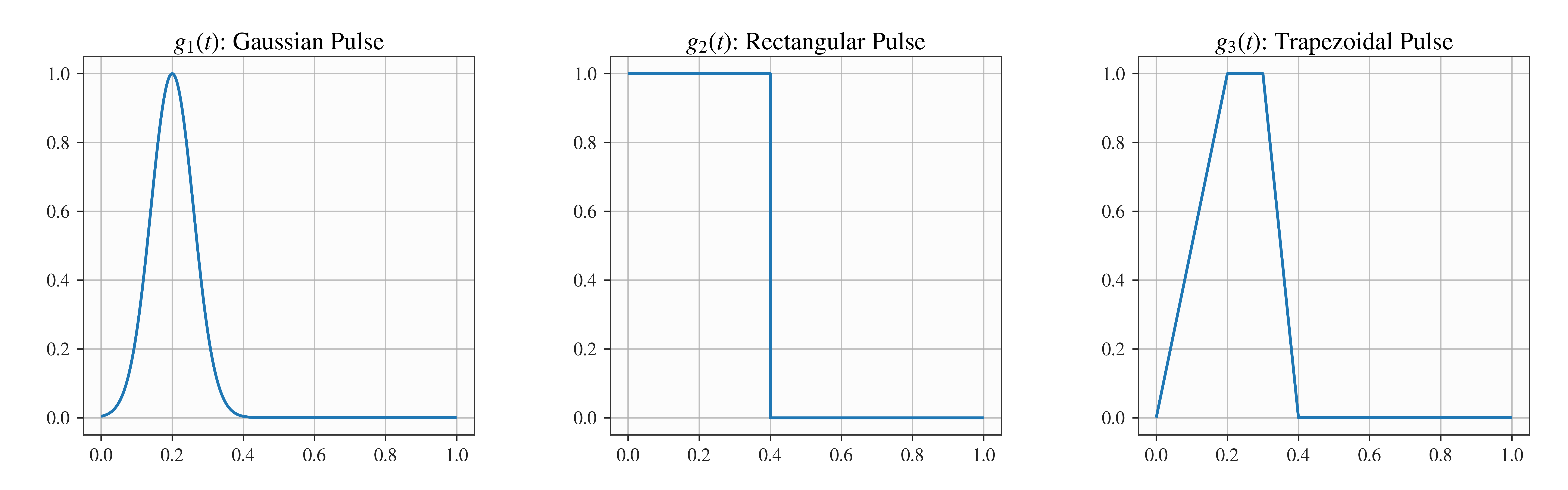}
    \caption{Plots of the functions $g_1$, $g_2$, and $g_3$, respectively.}
      \label{fig:profiles}
\end{figure}

{
\begin{remark}[The temporal profiles]\label{rem:profiles-zeros}
For the three profiles just displayed the symbol is available in closed form, so that the hypothesis $\widehat g\neq0$ a.e.\ of Corollary  \ref{cor:spectrum-Tg}(iii) can be checked rather than assumed. Since $g_1(t)=e^{-144(t-0.2)^{2}}$,
$$
  \widehat g_1(\omega)=\sqrt{\tfrac{\pi}{144}}\,
     e^{-\omega^{2}/576}\,e^{-0.2\,i\omega},
  \qquad \widehat g_1(0)=\tfrac{\sqrt\pi}{12}\approx0.1477,
$$
which vanishes nowhere. For the rectangular profile $g_2=\mathbf 1_{[0,\,0.4]}$,
$$
  \widehat g_2(\omega)=\frac{1-e^{-0.4\,i\omega}}{i\omega},
  \qquad \widehat g_2(0)=\tfrac25 ,
$$
with simple zeros at $\omega=5\pi k$, $k\in\mathbb{Z}\setminus\{0\}$. For the trapezoidal profile $g_3$, supported in $[0,0.4]$, one has
$g_3''=5\delta_{0}-5\delta_{0.2}-10\delta_{0.3}+10\delta_{0.4}$ in the sense of distributions, whence, writing $z=e^{-i\omega/10}$,
$$
  \widehat g_3(\omega)=-\,\frac{5\,(1-z)^{2}\,(2z^{2}+2z+1)}{\omega^{2}},
  \qquad \widehat g_3(0)=\tfrac14 .
$$
The roots of $2z^{2}+2z+1$ are $(-1\pm i)/2$, of modulus $\sqrt2/2$, so the only zero on $|z|=1$ comes from $z=1$: the zeros of $\widehat g_3$ are the frequencies $\omega=20\pi k$, $k\in\mathbb{Z}\setminus\{0\}$, all of them double.

In each case the zero set of $\widehat g$ is countable, hence Lebesgue-null, and $T_g$ is injective; by Corollary  \ref{cor:spectrum-Tg}(iv), however, $T_g^{-1}$ is unbounded on its range for each of the three. Finally, all three profiles are nonnegative, so that $\|\widehat g\|_\infty=\widehat g(0)=\int_{\mathbb{R}}g\,dt$ and
$$
  \sigma\big(T_{g_1}^{*}T_{g_1}\big)=[0,\,0.02182],\quad
  \sigma\big(T_{g_2}^{*}T_{g_2}\big)=[0,\,0.16],\quad
  \sigma\big(T_{g_3}^{*}T_{g_3}\big)=[0,\,0.0625].
$$

\end{remark}
}

{

\subsection{Verification of the time-reversed solver}\label{verficacion}

We verify the backward solver of Subsection  \ref{sec:BP} independently of the deconvolution step using a manufactured solution. On
$\Omega=(-1,1)^2$, define
\[
  \boldsymbol W(\boldsymbol x)
  =
  \begin{pmatrix}
    \cos(\pi x_1)\cos(\pi x_2)\\
    \sin(\pi x_1)\sin(\pi x_2)
  \end{pmatrix},
  \qquad
  \theta(t)=\left(\frac{T-t}{T}\right)^3,
\]
and set
\[
  \boldsymbol w(\boldsymbol x,t)
  =\theta(t)\boldsymbol W(\boldsymbol x).
\]
A direct calculation gives
\[
  \operatorname{div}\boldsymbol W=0,
  \qquad
  \Delta\boldsymbol W=-2\pi^2\boldsymbol W.
\]
For constant Lam\'e parameters,
\[
  \operatorname{div}\sigma(\boldsymbol W)
  =
  \mu\Delta\boldsymbol W
  +(\lambda+\mu)\nabla\operatorname{div}\boldsymbol W
  =
  -2\pi^2\mu\,\boldsymbol W.
\]
Consequently, $\boldsymbol w$ solves
\[
  \rho\,\partial_t^2\boldsymbol w
  -\operatorname{div}\sigma(\boldsymbol w)
  =\boldsymbol F
\]
with the manufactured volume force
\[
  \boldsymbol F(\boldsymbol x,t)
  =
  \frac{T-t}{T^3}
  \left[
    6\rho+2\pi^2\mu(T-t)^2
  \right]\boldsymbol W(\boldsymbol x).
\]
We prescribe its exact trace as the Dirichlet datum on the entire boundary and impose the homogeneous terminal conditions
\[
  \boldsymbol w(\cdot,T)=0,
  \qquad
  \partial_t\boldsymbol w(\cdot,T)=0.
\]

The boundary trace is nonzero for $t<T$, so the test exercises the imposition of nonhomogeneous Dirichlet data and the associated
mass and stiffness coupling. Moreover, $\theta(0)=1$, and hence the exact field at the end of the backward integration is
\[
  \boldsymbol w(\cdot,0)=\boldsymbol W.
\]
No deconvolution or additional temporal cut-off is used in this experiment.

The same backward central-difference recurrence is employed, with the additional volume-load contribution $\Delta t^2\boldsymbol F_h^n$ on the right-hand side, where
\[
  (\boldsymbol F_h^n)_i
  =
  \int_\Omega
    \boldsymbol F(\boldsymbol x,t_n)
    \cdot\boldsymbol\phi_i(\boldsymbol x)
    \,d\boldsymbol x.
\]
Thus, before strong imposition of the boundary values, the update
takes the form
\[
  \mathbf M W^{n-1}
  =
  \mathbf M(2W^n-W^{n+1})
  -\Delta t^2\mathbf K W^n
  +\Delta t^2\boldsymbol F_h^n.
\]

The implementation uses the zero initialization $W^{N_T}=W^{N_T+1}=0$, with $W^{N_T+1}$ an auxiliary ghost level.
Although
$\theta(T)=\theta'(T)=\theta''(T)=0$,
this ghost value is not the exact value of the polynomial continuation of the manufactured solution, since
\[
  \boldsymbol w(\cdot,T+\Delta t)
  =
  -\left(\frac{\Delta t}{T}\right)^3\boldsymbol W.
\]
The discrepancy at that level is therefore of order $\Delta t^3$. The refinement study below evaluates the implemented initialization together with the subsequent time-stepping scheme.

We take $\rho=\mu=\lambda=1$ and $T=10$, and refine
$h=2/n_x$ and $\Delta t=T/N_T$ simultaneously, keeping
\[
  \frac{c_P\Delta t}{h}\approx0.260,
  \qquad
  c_P=\sqrt{\frac{\lambda+2\mu}{\rho}}.
\]
The error is measured at the end of the backward integration:
\[
  e(h,\Delta t)
  =
  \frac{
    \|\boldsymbol w_h(\cdot,0)-\boldsymbol W\|_{L^2(\Omega)^2}
  }{
    \|\boldsymbol W\|_{L^2(\Omega)^2}
  }.
\]

\begin{table}[htbp]
\centering
\begin{tabular}{|r|r|c|c|c|c|c|}
\hline
$n_x$ & $N_T$ & $h$ & $\Delta t$
& Relative $L^2$ error & Ratio & Order \\
\hline
15 & 500
& $1.333\times10^{-1}$
& $2.0\times10^{-2}$
& $8.4309\times10^{-2}$
& --- & --- \\
\hline
30 & 1000
& $6.667\times10^{-2}$
& $1.0\times10^{-2}$
& $2.2397\times10^{-2}$
& $3.76$ & $1.91$ \\
\hline
60 & 2000
& $3.333\times10^{-2}$
& $5.0\times10^{-3}$
& $5.6912\times10^{-3}$
& $3.94$ & $1.98$ \\
\hline
120 & 4000
& $1.667\times10^{-2}$
& $2.5\times10^{-3}$
& $1.4287\times10^{-3}$
& $3.98$ & $1.99$ \\
\hline
\end{tabular}
\caption{Convergence of the backward solver for the manufactured solution under joint spatial and temporal refinement at fixed Courant number. The ratio is the error on the preceding level divided by the current error, and the observed order is its
base-two logarithm.}
\label{tab:verification}
\end{table}
The observed orders approach two. A least-squares fit of $\log e$ against $\log h$ over the three finest levels gives an order of approximately $1.985$.
These results are consistent with combined errors of order $\mathcal O(h^2+\Delta t^2)$ for this smooth test.
Since $\Delta t$ is proportional to $h$, the experiment does not separate the spatial and temporal contributions.

The test provides an independent numerical check of the backward solver for smooth, divergence-free data with nonhomogeneous Dirichlet conditions. The convergence results support the combined implementation of the central-difference update, consistent mass matrix, boundary coupling, and initialization for this case. Since the manufactured field is divergence-free, the test does not independently verify the compressional response or the dependence on $\lambda$.

No inverse filtering is involved in this experiment. It therefore does not assess the stability of the deconvolution, the choice of the regularization parameter, or the propagation of deconvolution errors through the backward solver. It also does not assess the effect of the temporal cut-off used in the source-reconstruction experiments.
The third row of Table \ref{tab:verification} corresponds to the discretization used in the reconstruction experiments of Subsection \ref{la7.1}: at $h=3.333\times10^{-2}$ and $\Delta t=5\times10^{-3}$ the backward solver alone, with exact Dirichlet data and no deconvolution, reproduces the manufactured field to within $5.69\times10^{-3}$ in relative $L^2$ norm. The reconstruction errors reported there are of that same order. The two quantities are not directly comparable, since the manufactured field and the spatial source differ in smoothness and in spectral content; but the comparison indicates that at this resolution it is the discretization of the pipeline, rather than the regularization of the deconvolution step, that sets the scale of the attainable error under ideal data.

}

\subsection{Two-Dimensional Reconstruction Comparisons}\label{la7.1}

The purpose of this experiment is to compare the performance of the mollifier-based regularization with the classical Tikhonov regularization for the deconvolution step of the STR method, in two-dimensional simulations under ideal measurement conditions. By an \emph{ideal setting} we mean noise-free data, geophones uniformly distributed over all nodes of $\partial\Omega$, and a final time $T$ large enough for the complete wave propagation to be recorded. Working in this regime removes the noise amplification from the comparison: both methods are driven by the same forward data and the same discretization, so that any difference between them is attributable to the approximation bias of the filter alone.\\
We consider the following elastic parameters,
\[
  L=1, \qquad \rho = 1\ \text{[kg/m}^3],\qquad \mu = 1\ \text{[Pa]},\qquad \lambda = 1\ \text{[Pa]},
\]
which yield a P-wave speed of $\sqrt{3}$  [m/s] and an S-wave speed of $1$  [m/s].From the same synthetic boundary measurements, generated by a known spatial source $\boldsymbol{f}$ specified below, we run the STR procedure twice, once with each regularization, and compare the resulting errors.\\

Let $\xx=(x_1,x_2)\in\mathbb{R}^2$ and $\sigma=0.2$. The spatial source is $\boldsymbol{f}(\xx)=(f_1(\xx),f_2(\xx))^{T}$,
where
$
f_1(\xx)=-\frac{1}{2\sigma^2}(x_1+x_2)\exp\!\left(-\frac{x_1^2+x_2^2}{2\sigma^2}\right),
$
and
$
f_2(\xx)=-\frac{1}{2\sigma^2}(x_2-x_1)\exp\!\left(-\frac{x_1^2+x_2^2}{2\sigma^2}\right).
$\\
In particular, for $\sigma=0.2$, we obtain
\[
\boldsymbol{f}(\xx)=
\begin{pmatrix}
-12.5(x_1+x_2)\exp\!\left(-\dfrac{x_1^2+x_2^2}{0.08}\right)\\[0.6em]
-12.5(x_2-x_1)\exp\!\left(-\dfrac{x_1^2+x_2^2}{0.08}\right)
\end{pmatrix}.
\]

\medskip
For both methods the regularization parameter is selected by minimizing the relative $L^2$ error against the known source $\boldsymbol{f}$; the reported values therefore correspond to the optimum of each scheme. All runs share the same forward data: domain $\Omega=(-1,1)^2$, final time $T=10$, $N_T=2000$ time steps ($\Delta t=0.005$), a uniform mesh of $60\times 60$ $\mathbb{P}_1$ elements ($h=0.0333$), and geophones at every boundary node. The mollifier width was swept over $\beta\in[5\times10^{-4},\,10^{-2}]$ and the Tikhonov constant over $c_0\in[10^{-8},\,10^{-2}]$.\\

Table \ref{tab:comp} collects the outcome. Under optimal parameter selection, mollification and Tikhonov perform comparably in the noise-free regime, with no systematic advantage for either method. We emphasize that these figures reflect best-case (oracle) parameter choice rather than an a posteriori selection rule.

\begin{table}[H]
\centering
\begin{tabular}{|c|c|c|c|c|}
\hline
Profile & $\beta^\ast$ & Mollifier error & $c_0^\ast$ & Tikhonov error\\
\hline\hline
$g_1$ & $0.00488$ & $0.4613\%$ & $5.6234\times10^{-5}$ & $0.3178\%$\\
$g_2$ & $0.00300$ & $0.5139\%$ & $1.3335\times10^{-6}$ & $0.5356\%$\\
$g_3$ & $0.00350$ & $0.5101\%$ & $1.7783\times10^{-5}$ & $0.4996\%$\\
\hline
\end{tabular}
\caption{Relative $L^2$ reconstruction error at the optimal regularization parameter, mollification vs.\ Tikhonov, for the three temporal profiles. The forward data are identical in all cases.}
\label{tab:comp}
\end{table}

\begin{figure}[htbp]
    \centering
   \includegraphics[width=1\linewidth]{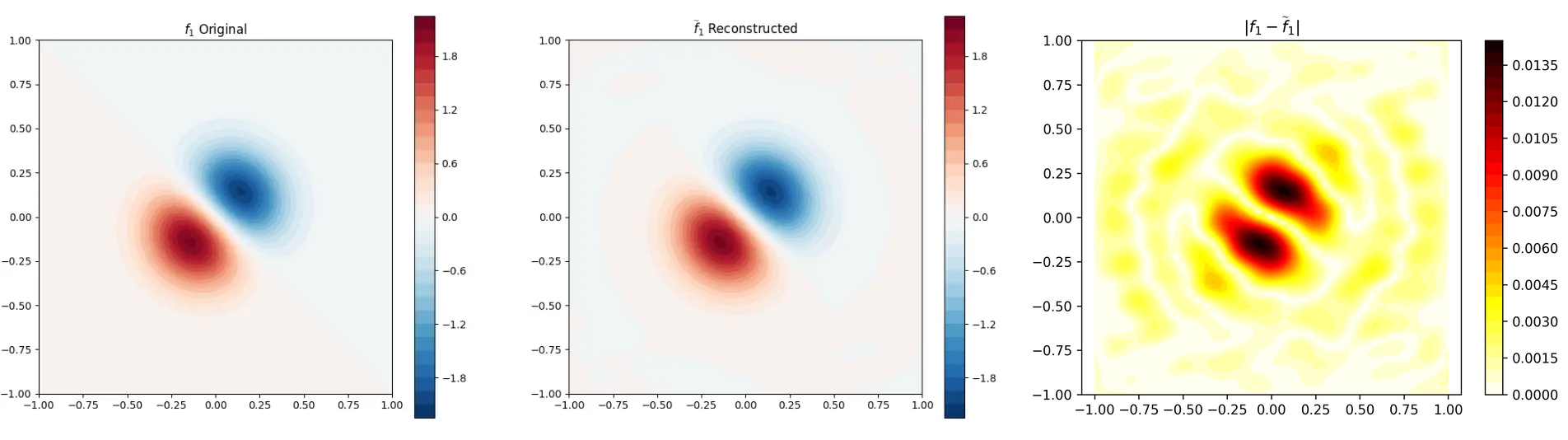}
      \caption{Exact source $f_1(\xx)$ on the left and the corresponding source reconstructed with mollification in the center, with an optimal $\beta=0.00300$. Relative error of $0.5139\%$ for the separated source term $g_2(t)\boldsymbol{f}(\xx)$. The right panel shows the pointwise absolute reconstruction error $|f_1(\xx)-\widetilde{f}_1(\xx)|$.}
    \label{fig:rec_g2}
\end{figure}

\begin{figure}[htbp]
   \centering
    \includegraphics[width=0.495\linewidth]{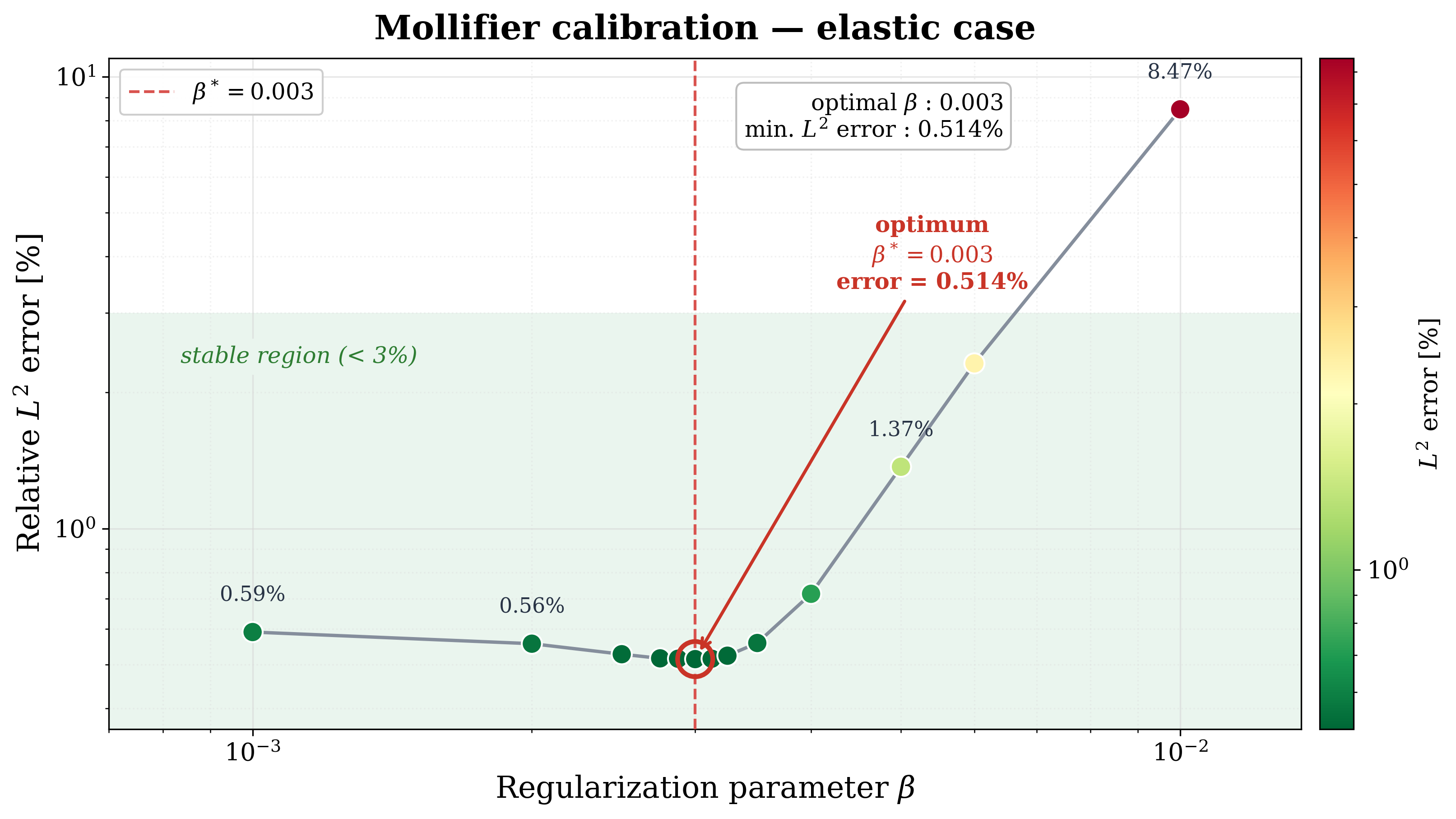}
    \includegraphics[width=0.495\linewidth]{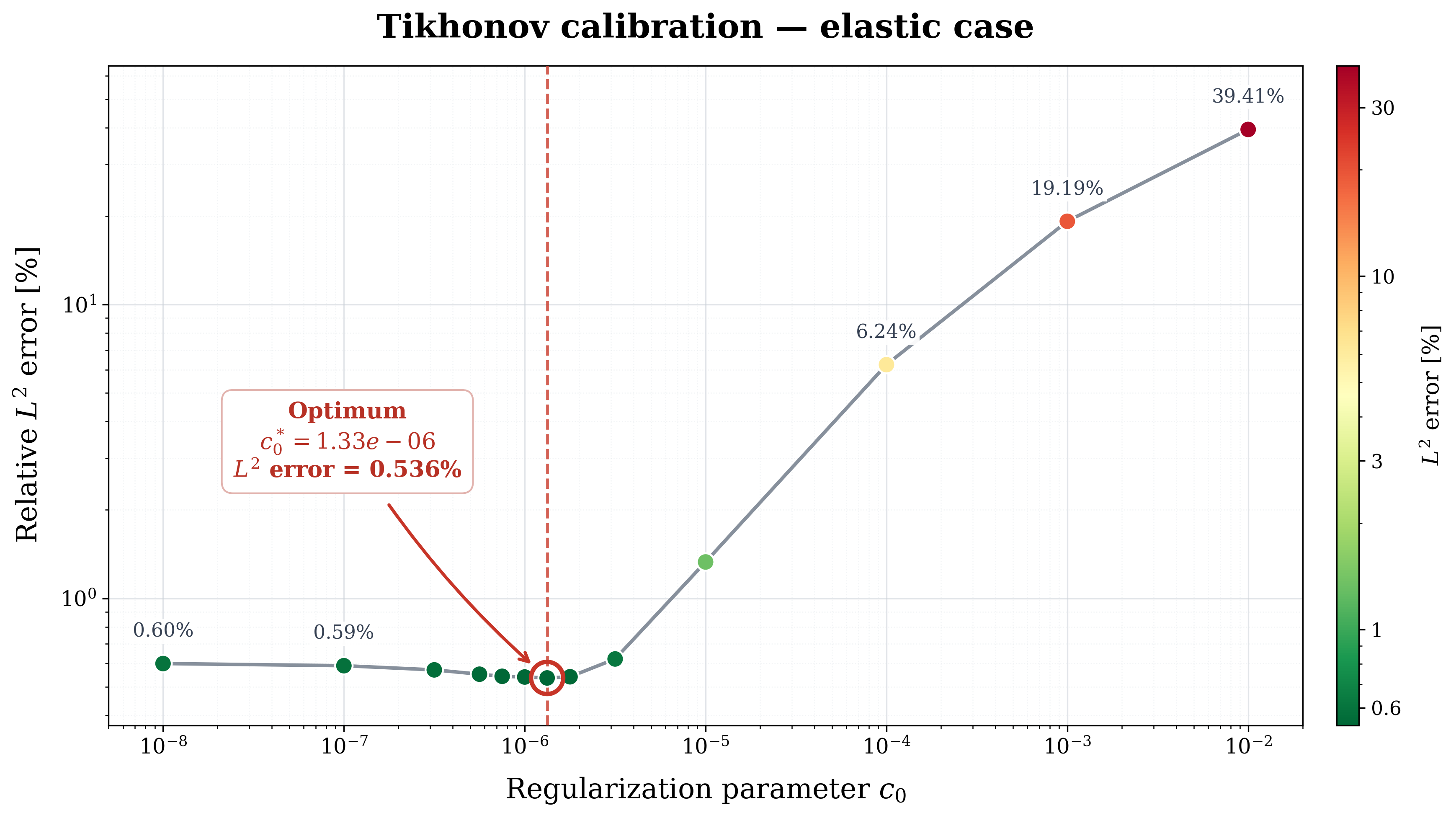}
        \caption{Graphical representation of the reconstruction error as a function of $\beta$ for the mollifier-based deconvolution method and its corresponding minimum attained error, versus the graphical representation of the reconstruction error as a function of $\alpha=c_0$ for the Tikhonov deconvolution method and its corresponding minimum attained error. $\boldsymbol{f}(\xx)g_2(t)$}
    \label{fig:curves_g2}
\end{figure}

\subsection{Numerical verification of the bias bound}\label{sec:verif}

The reconstruction experiments of Subsection  \ref{la7.1} report the end-to-end relative error $\|\boldsymbol{f}-\widetilde{\boldsymbol{f}}\|_{L^2}/\|\boldsymbol{f}\|_{L^2}$ between the exact and reconstructed sources. The bounds derived in Section \ref{sec6}, however, act on a different quantity: the error $\|m_{\boldsymbol{v}}-m_{\boldsymbol{v}}^\beta\|_{L^2}$ of the deconvolved boundary trace. We now isolate this quantity in order to test the bound directly, with no backward propagation in between.

\paragraph{Reference trace, exact data and error metric.}
A reference $m_{\boldsymbol{v}}^{\mathrm{true}}$ cannot be obtained by deconvolving $m_{\boldsymbol{u}}$: the output of any inversion scheme already carries the choice of $\beta$ and its regularization error, and using it as ground truth would make the comparison circular. Since $\boldsymbol f$ is known in the synthetic setting, we instead generate $m_{\boldsymbol{v}}^{\mathrm{true}}$ by solving the auxiliary initial-value problem  \eqref{inic-eq} \emph{forward in time}, with no source term and initial velocity $\partial_t\boldsymbol{v}(\cdot,0)=\rho^{-1}\boldsymbol{f}$, reading the trace $\partial_t\boldsymbol{v}|_{\partial\Omega}$ with the same centered differences used for $m_{\boldsymbol{u}}$; this is a well-posed forward computation and involves no inversion. The data are then formed by the causal discrete convolution $m_{\boldsymbol{u}}(\boldsymbol{y},t_n)=\Delta t\sum_{k=0}^{n}m_{\boldsymbol{v}}^{\mathrm{true}}(\boldsymbol{y},t_{n-k})\,g(t_k)$ on the same grid, so that hypothesis  \eqref{exactos} holds exactly at the discrete level and the filter is the only source of error in $m_{\boldsymbol{v}}^\beta$. The error is measured in the discrete norm of Remark  \ref{rem:delta-discrete},
$E(\beta)=\|m_{\boldsymbol{v}}^{\mathrm{true}}-m_{\boldsymbol{v}}^\beta\|_{2,h}/\|m_{\boldsymbol{v}}^{\mathrm{true}}\|_{2,h}$, the sums running over all boundary nodes and time levels.

\begin{figure}[!htbp]
   \centering
   \includegraphics[width=0.5\linewidth]{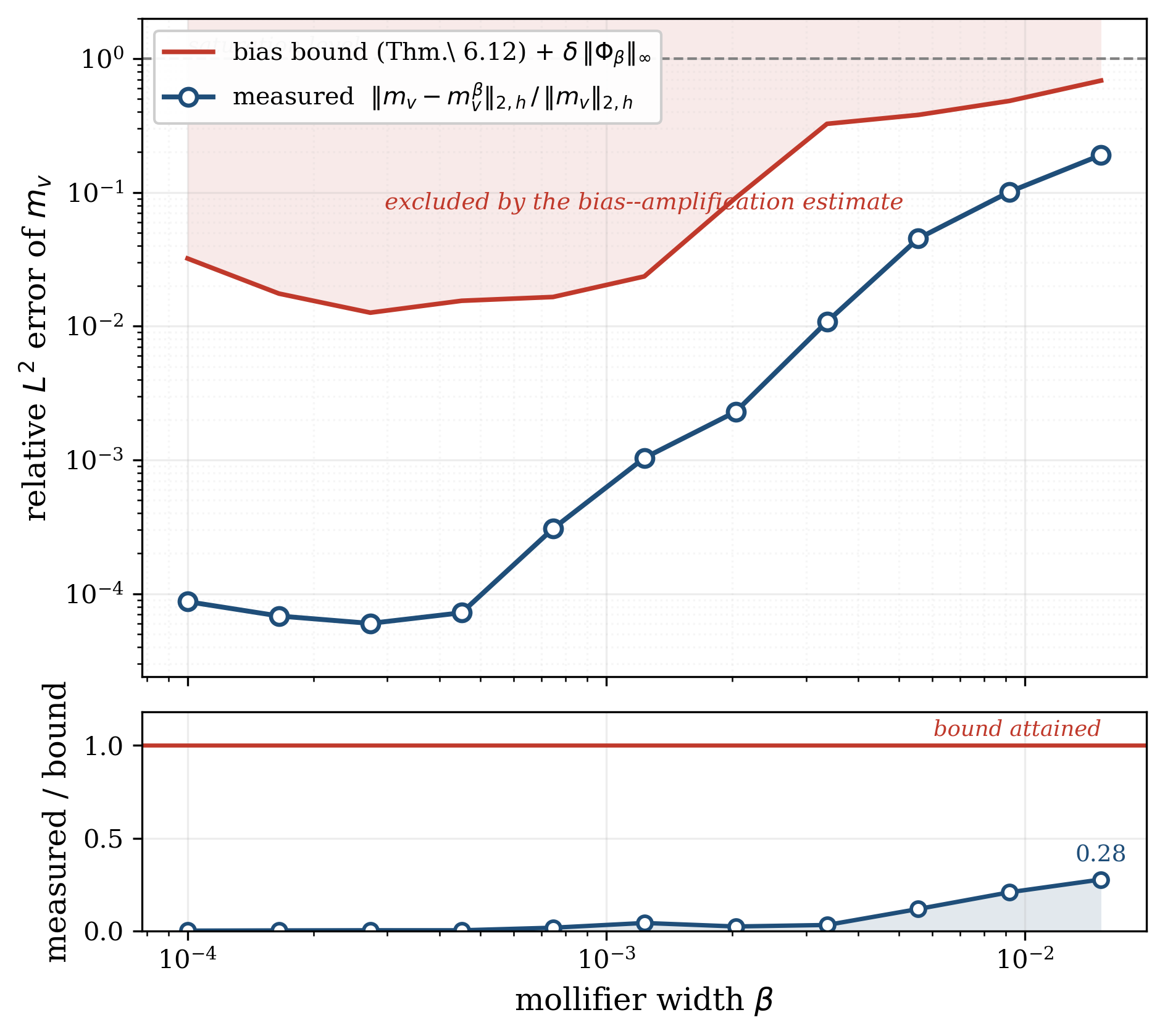}
   \caption{Relative $L^2$ error $E(\beta)$ of the deconvolved boundary trace for the profile $g_2$ (blue), against the bound  \eqref{eq:cota-discreta} (red); the shaded region is excluded by the estimate. The lower panel shows the ratio of the two.}
   \label{fig:verif}
\end{figure}

\paragraph{Results.}
The experiment is repeated for the three temporal profiles, sweeping $\beta$ over twelve values on a logarithmic grid spanning $[10^{-4},\,2.5\times10^{-2}]$. The auxiliary problem carries no source term, and its initial velocity $\rho^{-1}\boldsymbol f$ does not involve $g$, so the reference trace is the same in the three experiments: $M_1=40.4$, $M_4=8.74\times10^{5}$ and $\|m_{\boldsymbol v}^{\mathrm{true}}\|=4.21$ throughout, and only the symbol $\widehat g$ changes from one to the next. Figure  \ref{fig:verif} displays $E(\beta)$ for $g_2$ together with the bound, and Table  \ref{tab:verif} collects the indicators for the three profiles.

The quantity compared with $E(\beta)$ is the right-hand side of Theorem  \ref{principal}, normalized by $\|m_{\boldsymbol v}\|$ and augmented with the amplification term of Proposition  \ref{prop:bias-amp},
\begin{equation}\label{eq:cota-discreta}
  B(\beta)=\frac{1}{\|m_{\boldsymbol v}\|}\inf_{\omega_g>0}
  \left[\tfrac12 M_1\beta+\frac{\beta^4M_4}{4\,g_0(\omega_g)^2}
        +\|\Pi_{>\omega_g}m_{\boldsymbol v}\|\right]
  +\|\Phi_\beta\|_\infty\,\frac{\delta}{\|m_{\boldsymbol v}\|},
\end{equation}
with $g_0(\omega_g)=\min_{|\omega|\leqslant\omega_g}|\widehat g(\omega)|$. The infimum is evaluated numerically over a fine grid of $\omega_g$, since the pair $(g_0,\omega_g)$ of Hypothesis  \ref{hipo1} is not prescribed by the theorem. The perturbation $\delta$ does not vanish even here: the data are built by a convolution truncated at $t=T$, so the part of $g*m_{\boldsymbol v}^{\mathrm{true}}$ falling beyond the observation window is absent from $m_{\boldsymbol u}$. Relative to $\|m_{\boldsymbol v}^{\mathrm{true}}\|$ it amounts to $5.6\times10^{-7}$, $1.2\times10^{-6}$ and $9.0\times10^{-7}$ for $g_1$, $g_2$ and $g_3$ respectively.

The bound is satisfied at every one of the twelve values of $\beta$ and for the three profiles, and is nowhere tight: the largest ratio $E(\beta)/B(\beta)$ is the $0.275$ of $g_2$ (Table  \ref{tab:verif}).

\begin{table}[h!]
\centering
\begin{tabular}{|c|c|c|c|c|c|}
\hline
Profile & $\beta^\ast$ & $E(\beta^\ast)$ & $\max_\beta E/B$ & Slope (bias branch) & $\delta/\|m_{\boldsymbol v}\|$\\
\hline\hline
$g_1$ & $7.46\times10^{-4}$ & $4.37\times10^{-5}$ & $0.118$ & $2.60$ & $5.6\times10^{-7}$\\
$g_2$ & $2.73\times10^{-4}$ & $6.00\times10^{-5}$ & $0.275$ & $2.15$ & $1.2\times10^{-6}$\\
$g_3$ & $7.46\times10^{-4}$ & $4.87\times10^{-5}$ & $0.182$ & $2.61$ & $9.0\times10^{-7}$\\
\hline
\end{tabular}
\caption{Verification of the bound at the level of the deconvolved trace: location and value of the minimum of $E(\beta)$, largest fraction of the bound  \eqref{eq:cota-discreta} attained over the twelve values of $\beta$, exponent of the log--log fit on the bias branch, and relative size of the perturbation $\delta$.}
\label{tab:verif}
\end{table}

\paragraph{Bias branch ($\beta>\beta^\ast$).}
To the right of the minimum, $E(\beta)$ grows with $\beta$, the bias term being dominant there. A log--log fit over the points to the right of $\beta^\ast$ gives the exponents $2.60$, $2.15$ and $2.61$ reported in Table  \ref{tab:verif}, with $R^2\geqslant0.98$ in the three cases. All of them exceed the exponent $1$ of the leading term $\tfrac12M_1\beta$ of Theorem  \ref{principal}, which is consistent with an upper bound and is explained by the mollifier being even. Indeed, $1-\widehat\varphi_\beta(\omega)=1-e^{-\beta^2\omega^2/2}\leqslant\tfrac12\beta^2\omega^2$, so that
\[
  \tau_1(\beta)=\|m_{\boldsymbol v}-\varphi_\beta*m_{\boldsymbol v}\|_{L^2}
  \;\leqslant\;\tfrac12 M_2\,\beta^{2},
  \qquad M_2=\|m_{\boldsymbol v}''\|_{L^2},
\]
whenever $m_{\boldsymbol v}\in H^2(\mathbb R)$. The order $\beta$ of Theorem  \ref{teo67} is the worst case under the sole hypothesis $m_{\boldsymbol v}\in H^1$; the traces produced by the auxiliary problem are smoother than that, and the measured exponents, which also reflect the decay of $\widehat{m_{\boldsymbol v}}$ at high frequency, exceed $2$.

\paragraph{Amplification branch ($\beta<\beta^\ast$).}
To the left of the minimum, $E(\beta)$ grows as $\beta\to 0^+$, which at first sight may appear to contradict the asymptotic consistency stated in Theorem \ref{consistencia_asintotica}. It does not. Theorem \ref{consistencia_asintotica} assumes the identity
$m_{\boldsymbol{u}}=T_g m_{\boldsymbol{v}}$ to hold \emph{exactly}, whereas in any finite-precision computation it holds only up to a
perturbation $\delta$ of Table  \ref{tab:verif}. By Proposition  \ref{prop:bias-amp} the error is then bounded by the bias plus $\|\Phi_\beta\|_\infty\,\delta$, and $\|\Phi_\beta\|_\infty$ diverges as $\beta\to0^+$, since $\widehat\varphi_\beta\to1$ and $\Phi_\beta$ approaches the unbounded inverse $1/\widehat g$. The left branch is therefore the numerical signature of the ill-posedness of the deconvolution, and the reason why a finite optimum $\beta^\ast>0$ exists for every perturbation level.

\paragraph{Link with the reconstruction calibration.}
The optimum of the deconvolution step in isolation does not coincide with the optimum of the full pipeline. The values of $\beta^\ast$ in Table  \ref{tab:verif} lie between $2.7\times10^{-4}$ and $7.5\times10^{-4}$, whereas the end-to-end calibration of Subsection  \ref{la7.1} selects values between $3.0\times10^{-3}$ and $4.9\times10^{-3}$, an order of magnitude larger. The two quantities are not comparable: the first balances the bias of the filter against the amplification of a perturbation of relative size $10^{-6}$, whereas the second is measured on a quantity whose error, at this resolution, is dominated by the discretization of the backward propagation (Subsection  \ref{verficacion}). The end-to-end optimum is therefore not determined by the deconvolution step alone.

\subsection{Reconstruction under additive noise}\label{sec:noise}

The comparison of Subsection \ref{la7.1} is carried out on noise-free data, a regime in which the two regularizations perform comparably. Their different frequency responses can lead to different levels of noise amplification. We therefore repeat the reconstruction experiment with additive noise for the three temporal profiles.

\paragraph{Noise model and protocol.}
The perturbed data are $m_{\boldsymbol u}^\delta=m_{\boldsymbol u}+\boldsymbol\xi$, with the entries of $\boldsymbol\xi$ i.i.d.\ centred Gaussian of standard deviation $\eta\operatorname{rms}(m_{\boldsymbol u})$, so that $\eta$ is the relative noise level in the sense of Remark  \ref{rem:delta-discrete}; we take $\eta\in\{15\%,30\%,40\%\}$. For each profile, noise level and method, the regularization parameter is selected by minimizing the relative $L^2$ error against the known source on one noise realization, over a logarithmic grid refined three times around the minimum ($13$ to $16$ evaluations per case). The error is then measured at the selected parameter on five further realizations, independent of the one used for the selection, and the two methods see the same five realizations. The discretization and the spatial source are those of Subsection  \ref{la7.1}.

\begin{table}[htbp]
\centering
\small
\setlength{\tabcolsep}{4pt}
\begin{tabular}{|c|c||c|c|c||c|c|c|c|}
\hline
\multicolumn{2}{|c||}{} &
\multicolumn{3}{c||}{Mollification} &
\multicolumn{4}{c|}{Tikhonov} \\
\hline
Profile & $\eta$ &
$\beta^{*}$ & $\|\Phi_{\beta^*}\|_\infty$ & error &
$c_0^{*}$ & $\|\Phi_{c_0^*}\|_\infty$ & error & ratio \\
\hline
\hline

$g_1$ & $15\%$ &
$7.50\times10^{-3}$ & $19.5$ & $2.04\pm0.10\,\%$ &
$3.16\times10^{-4}$ & $28.1$ & $3.63\pm0.16\,\%$ & $1.78$ \\
\hline
      & $30\%$ &
$8.75\times10^{-3}$ & $16.3$ & $3.32\pm0.15\,\%$ &
$5.62\times10^{-4}$ & $21.1$ & $5.86\pm0.21\,\%$ & $1.76$ \\
\hline
      & $40\%$ &
$9.38\times10^{-3}$ & $15.1$ & $4.07\pm0.18\,\%$ &
$5.62\times10^{-4}$ & $21.1$ & $7.12\pm0.31\,\%$ & $1.75$ \\
\hline

$g_2$ & $15\%$ &
$7.37\times10^{-3}$ & $74.0$ & $6.26\pm0.46\,\%$ &
$7.50\times10^{-4}$ & $18.3$ & $21.09\pm0.20\,\%$ & $3.37$ \\
\hline
      & $30\%$ &
$8.88\times10^{-3}$ & $52.1$ & $9.83\pm0.76\,\%$ &
$1.33\times10^{-3}$ & $13.7$ & $26.83\pm0.30\,\%$ & $2.73$ \\
\hline
 & $40\%$ & 
 $9.25\times10^{-3}$ & $49.3$ & $11.71\pm0.95\,\%$
& $1.78\times10^{-3}$ & $11.9$ & $29.34\pm0.33\,\%$ & $2.51$ \\
\hline

$g_3$ & $15\%$ &
$7.00\times10^{-3}$ & $32.5$ & $4.27\pm0.25\,\%$ &
$4.22\times10^{-4}$ & $24.3$ & $7.21\pm0.21\,\%$ & $1.69$ \\
\hline
      & $30\%$ &
$8.63\times10^{-3}$ & $25.1$ & $6.48\pm0.37\,\%$ &
$7.50\times10^{-4}$ & $18.3$ & $10.10\pm0.27\,\%$ & $1.56$ \\
\hline
      & $40\%$ &
$9.38\times10^{-3}$ & $22.4$ & $7.60\pm0.42\,\%$ &
$1.00\times10^{-3}$ & $15.8$ & $11.55\pm0.27\,\%$ & $1.52$ \\
\hline

\end{tabular}
\caption{Relative $L^2$ reconstruction error under additive noise, at the selected parameter of each method. Errors are means over five noise realizations, with the sample standard deviation; the last column is the ratio of the Tikhonov error to the mollification
error, both taken as means.}
\label{tab:noise}
\end{table}

\begin{figure}[!htbp]
  \centering
  \includegraphics[width=0.95\linewidth]{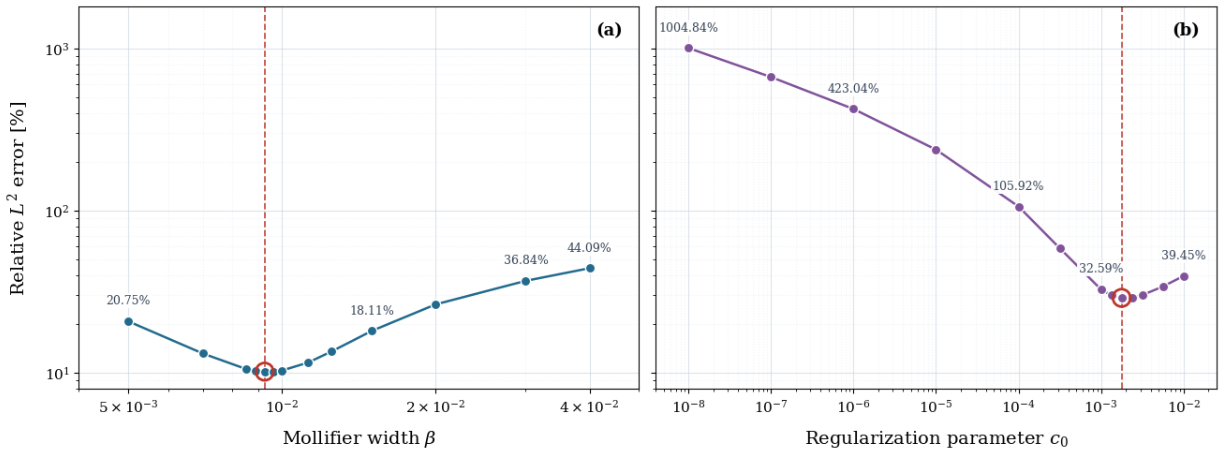}
  \caption{Calibration curves for the profile $g_2$ at $\eta=40\%$: relative $L^2$ reconstruction error as a function of the regularization parameter of each method, on a common vertical scale. The circled marker is the selected parameter: $\beta^{*}=9.25\times10^{-3}$ with $10.14\%$ for mollification, $c_0^{*}=1.78\times10^{-3}$ with $28.91\%$ for Tikhonov.}
\label{fig:cal_g2_40}
\end{figure}

\begin{figure}[!htbp]
  \centering
  \includegraphics[width=0.95\linewidth]{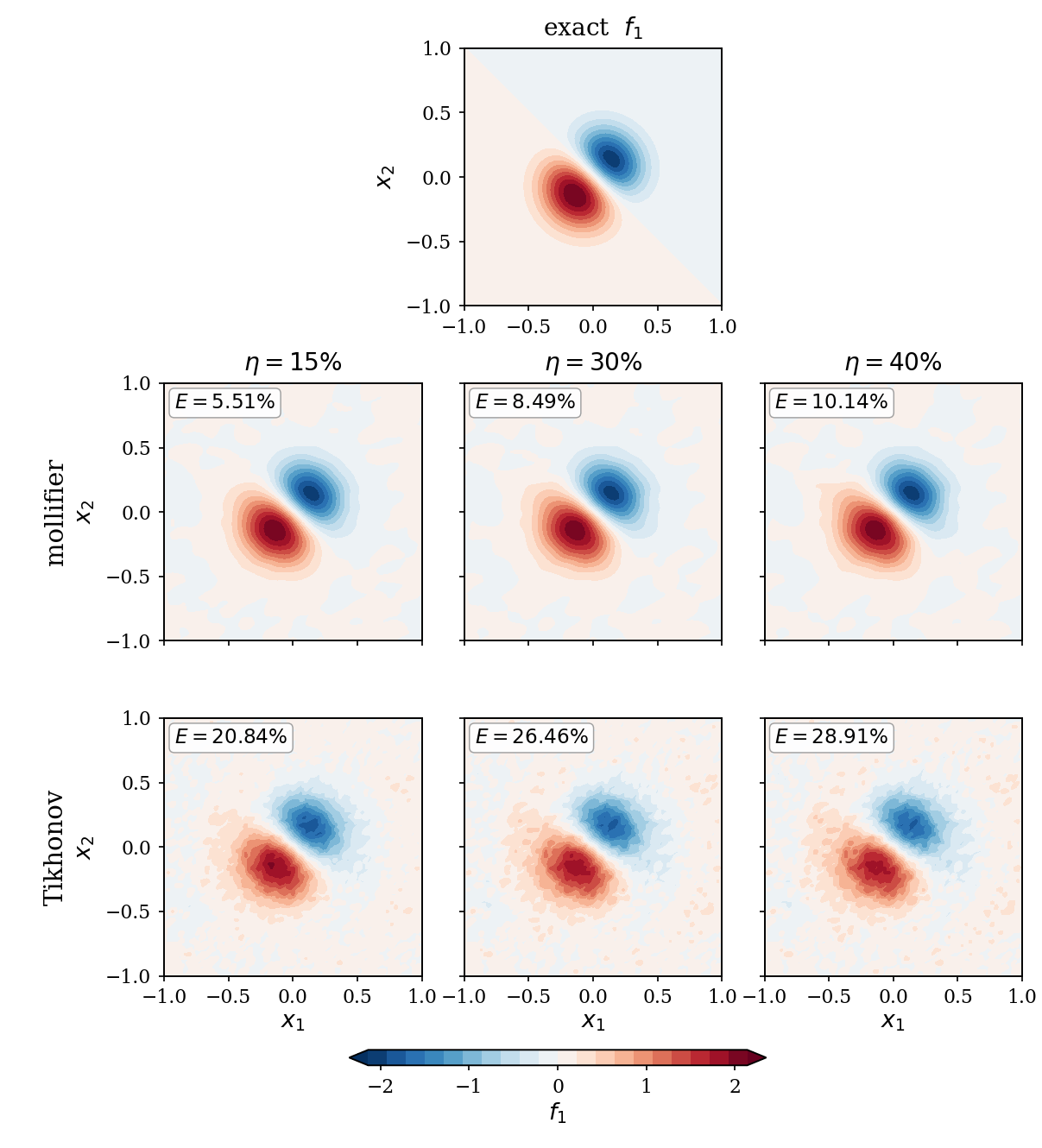}
  \caption{Reconstruction of the first component $f_1$ for the profile $g_2$.  Top: the exact source. Middle row: variational mollification; bottom row:  Tikhonov regularization; columns correspond to the noise levels  $\eta = 15\%,\,30\%,\,40\%$, each reconstruction computed at its own optimal parameter. All seven panels share a single colour scale, fixed by $\max|f_1|$ of the exact source; values outside that range are drawn in the end colours. The quantity $E$ is the relative $L^2$ error of the full vector
  field. Along the middle row the mollified reconstruction is essentially unchanged, losing at most $1.6\%$ of the peak amplitude; along the bottom row the Tikhonov reconstruction degrades steadily, losing $6.1\%$, $8.9\%$ and $10.9\%$ of the peak amplitude and accumulating a high-frequency speckle that
  spreads over the whole domain.}
  \label{fig:recon_g2}

\end{figure}

\paragraph{Results.}
Mollification attains the smaller error in all nine cases, by a factor between $1.5$ and $1.8$ for $g_1$ and $g_3$, and between $2.5$ and $3.4$ for $g_2$. The separation is not an effect of averaging: mollification is better in each of the $45$ paired realizations, and in every case the worst of its five reconstructions is more accurate than the best of the five Tikhonov ones.

\paragraph{Where the advantage comes from.}
The worst-case amplification factor does not decide the comparison. The mollification filter has the larger $\|\Phi\|_\infty$ for $g_2$ and $g_3$, by factors of about $4$ and $1.4$, and the smaller one for $g_1$, yet it yields the smaller error for the three profiles. For $g_2$ the peak of $|\Phi_{\beta^*}|$ is attained at $|\omega|\approx15$, next to the first zero $\omega=5\pi$ of $\widehat g_2$, where the penalty $|1-\widehat\varphi_\beta|^2$ is still small; it is a narrow resonance and does not describe the action of the filter on the rest of the spectrum. Two other quantities are more informative, one for each term of the decomposition of Proposition  \ref{prop:bias-amp}.

For the bias, consider the factor $1-\mathcal K(\omega)$ by which each method attenuates an exact frequency component of $m_{\boldsymbol v}$, with $\mathcal K=\mathcal K_\beta$ of  \eqref{kbeta} for mollification and $\mathcal K=|\widehat g|^2/(|\widehat g|^2+c_0)$ for Tikhonov, evaluated at the energy-weighted frequency of the trace, $\bar\omega=M_1/\|m_{\boldsymbol v}\|\approx9.6$ (Subsection  \ref{sec:verif}). At the selected parameters it is between $5.5$ and $10.5$ times larger for Tikhonov than for mollification, in all nine cases: the constant $c_0$ perturbs the band in which the trace carries its energy, whereas $|1-\widehat\varphi_\beta|^2$ is negligible there.

For the noise, the relevant quantity under i.i.d.\ perturbations is not the peak of the multiplier but its root mean square over the frequency grid, $\gamma(\Phi)=\big(N_{\mathrm{fft}}^{-1}\sum_k|\Phi_k|^2\big)^{1/2}$, which by Parseval's identity is the gain of the circulant filter on white noise. It is smaller for mollification in all nine cases, by a factor between $1.1$ and $1.9$. At high frequency the mollification multiplier carries the Gaussian factor $\widehat\varphi_\beta$ and vanishes rapidly, whereas the Tikhonov multiplier behaves like $\overline{\widehat g}/c_0$ and decays only as fast as the symbol itself.

At the selected parameter values, mollification attenuates the exact signal less at the frequency examined and has a lower root-mean-square gain for white noise. These observations illustrate a mechanism that is not specific to the tested examples. In zero-order Tikhonov regularization, the penalty added to the denominator is constant across frequencies, although its relative effect depends on $|\widehat g(\omega)|^2$. With Gaussian mollification, the penalty $|1-\widehat\varphi_\beta(\omega)|^2$ vanishes at zero and increases with $|\omega|$, while the numerator also contains the smoothing factor $\widehat\varphi_\beta(\omega)$. By choosing $\beta$, the practitioner controls the frequency scale of this transition: a larger $\beta$ shifts the onset of appreciable damping towards lower frequencies. This can preserve informative frequencies while limiting noise amplification elsewhere when the useful signal lies in a band where the convolution symbol is sufficiently large and the mollifier penalty remains small. The parameter does not allow independent tuning at each frequency, and the observed advantage does not establish lower bias across the full spectrum or general superiority over Tikhonov regularization.

\paragraph{Empirical parameter choice.}
For a fixed profile $\delta=\eta\,\|m_{\boldsymbol u}\|_{2,h}$, so the dependence of the selected parameters on $\eta$ is their dependence on $\delta$. Over the range tested, $\beta^*$ increases by a factor between $1.25$ and $1.34$ while $\eta$ increases by $2.67$; a log--log fit gives $\beta^*\propto\delta^{p}$ with $p=0.23$, $0.24$ and $0.30$ for $g_1$, $g_2$ and $g_3$, inside the admissible range $0<p<\tfrac12$ of Corollary  \ref{cor:choice}. For Tikhonov the corresponding exponent is $0.87$ for both $g_2$ and $g_3$; for $g_1$ the two largest noise levels selected the same value of $c_0$ on the search grid, and no exponent can be estimated. The weak dependence of $\beta^*$ on the noise level is consistent with the role of $\beta$ as a resolution width rather than a fidelity weight.

\paragraph{Caveats.}
First, the parameters were selected by minimizing the reconstruction error against the known source over the tested parameter values (Remark~\ref{rem:oracle}). The reported errors were then evaluated on separate noise realizations. Second, the mollification error varies more across realizations than the Tikhonov one for $g_2$ and $g_3$ (relative standard deviation $7$--$8\%$ and about $6\%$, against $1\%$ and $2$--$3\%$), and about as much for $g_1$ ($4.5$--$5\%$ against $3.6$--$4.5\%$); in no case does this dispersion approach the separation between the two methods. Third, the advantage narrows as the noise grows: markedly for $g_2$, from a factor $3.37$ at $\eta=15\%$ to $2.51$ at $\eta=40\%$, and more mildly for $g_3$ and $g_1$.

\begin{remark}
The bias--amplification estimate of Proposition \ref{prop:bias-amp} was checked numerically in the same way as the noise-free bound of
Section \ref{sec:verif}. It is never violated in any of the cases reported here. It is, however, quantitatively loose: the measured error never exceeds about one sixth of the predicted value. The reason is structural. The estimate controls the data term by $\delta\,\|\Phi_\beta\|_\infty$, that is, by the worst-case amplification over all frequencies, whereas the perturbation $m_{\boldsymbol u}^\delta - m_{\boldsymbol u}$ produced by additive white noise is amplified by the root-mean-square gain
\[
  \gamma(\Phi_\beta)
  = \Bigl(\frac{1}{N}\sum_{k} |\Phi_\beta(\omega_k)|^{2}\Bigr)^{1/2},
\]
which is considerably smaller: for $g_1$ at $\eta = 40\%$ one has $\|\Phi_{\beta^{*}}\|_\infty = 15.1$ against $\gamma(\Phi_{\beta^{*}}) = 2.52$, a factor of six that accounts for the observed slack. As a consequence the predicted error exceeds $1$ in most of
the cases with $\eta \ge 30\%$, so the estimate cannot by itself discriminate against the trivial reconstruction $m_{\boldsymbol v}^{\beta} \equiv 0$. What it does predict correctly is the \emph{location} of the optimum: for $g_3$ at $\eta = 15\%$ the minimizer of
the estimate coincides with the measured $\beta^{*}$, and at $\eta = 30\%$ it lies one grid point away. This is why $\beta$ is calibrated by the search of Section \ref{sec:noise} rather than by the estimate itself.
\end{remark}

\section{Conclusions}\label{conclusions}

We have proposed, analysed, and implemented a regularization strategy based on \emph{variational mollification} for the deconvolution step that lies at the  heart of the Source Time Reversal method in linear elasticity. The starting point is the observation that the STR pipeline reduces the reconstruction of a separable seismic source $\boldsymbol{f}(\boldsymbol{x})g(t)$ to the recovery of
an auxiliary boundary trace $m_{\boldsymbol{v}}$ from a Volterra equation of the first kind, a severely ill-posed deconvolution that governs the quality of the final reconstruction. In the Gaussian implementation, the mollifier width $\beta$ sets the frequency scale of the transition from weak to stronger attenuation. Unlike the constant penalty in zero-order Tikhonov regularization, the mollifier penalty varies with frequency.

On the theoretical side, we established a quantitative error bound for exact data (Theorem \ref{principal}) that isolates three distinct mechanisms: the mollification bias of order $\beta$, a higher-order variational correction of order $\beta^4$, and a fixed tail term measuring the spectral energy of $m_{\boldsymbol{v}}$ beyond the band where the convolution symbol is uniformly invertible. We complemented this with a consistency result (Theorem \ref{consistencia_asintotica}), which guarantees convergence as
$\beta\to 0^+$ for injective convolution and $m_{\boldsymbol{v}}\in L^2(\mathbb{R})$, without the regularity required by the quantitative estimate. Together, the two results delineate the behaviour of the method: a fixed-resolution bound that is explicit and useful for parameter selection, and an asymptotic guarantee that the renunciation of exact deconvolution is consistent in the limit.

The numerical experiments refine this picture, and they locate the advantage of the method precisely. Under ideal measurement conditions the two regularizations are comparable: with the parameter of each method chosen optimally, the relative reconstruction errors lie between $0.32\%$ and $0.54\%$ for the three temporal profiles, and neither method is uniformly better. This is to be expected, since with exact data there is little error to amplify, and at the resolution used the discretization of the backward propagation already contributes an error of the same order (Subsection  \ref{verficacion}). A direct verification at the level of the deconvolved trace (Subsection  \ref{sec:verif}) confirms the bound of Theorem  \ref{principal} at every value of $\beta$ and for the three profiles, the measured error never exceeding $28\%$ of the bound. On the bias branch that error grows with $\beta$ at a rate faster than the worst case of order $\beta$, an improvement attributable to the mollifier being even, whereas the branch on which it grows as $\beta\to0^{+}$ exhibits the amplification of the data perturbation as the numerical signature of the ill-posedness that motivates regularization in the first place. 

Under additive Gaussian noise at the three nominal levels tested, the ratio of mean reconstruction errors favors mollification in all nine configurations. In each configuration, the largest of the five errors observed with mollification is smaller than the smallest of the five errors observed with Tikhonov regularization. The experiments illustrate how a practitioner-controlled spectral transition can improve the trade-off between preserving useful frequencies and limiting noise amplification. At the selected parameter values, the lower attenuation at the frequency examined and the lower root-mean-square gain for white noise help explain the observed advantage, even though the worst-case amplification factor is larger for two of the three profiles. The observed gains are specific to the tested configurations and the oracle calibration protocol.

Several directions remain open. The error analysis is carried out for the continuous convolution operator with exact data; a fully discrete analysis, accounting for the finite time window, the periodization inherent to the discrete Fourier transform, and the interplay between the recording time $T$ and the local energy decay, would close the gap between the theory and the
implementation. The parameter $\beta$ has been selected here by minimizing the error against a known source, an oracle choice appropriate for assessing the method itself; a practical \emph{a posteriori} selection rule, in the spirit of the discrepancy principle or related criteria, is needed for the noisy regime and is the most immediate avenue for future work; it matters more for mollification than for Tikhonov, whose error curve has a wide, shallow minimum, whereas the mollification one is narrower and deeper. The extension to three dimensions is direct at the level of implementation and is in fact favoured by the exponential, rather than polynomial, local energy decay established in Theorem \ref{decayelasttheo}. We expect the variational mollification framework developed here, being agnostic to the underlying wave model, to transfer to other source identification problems governed by hyperbolic equations.

\section{Acknowledgements}\label{acknowledgements}

This work was supported by the Center for Mathematical Modeling (CMM) BASAL FB210005 for Center of Excellence from ANID-Chile.  


\section{Appendix}\label{app:proofs}

\begin{proof}[Proof of Corollary  \ref{cor:spectrum-Tg}]
With the Fourier convention fixed in Section \ref{Mollification}, $(2\pi)^{-1/2}\mathcal{F}$ is unitary on $L^2(\mathbb{R})$ and
$\mathcal{F}T_g\mathcal{F}^{-1}=M_{\widehat g}$ by the convolution theorem; unitarily equivalent operators have the same spectrum and the same norm.
 
(i) By Riemann--Lebesgue, $\widehat g\in C_0(\mathbb{R})$; being continuous and vanishing at infinity, $\widehat g$ extends continuously to the one-point compactification $\mathbb{R}\cup\{\infty\}$ with value $0$ at $\infty$. That space is compact and connected, so its image $\widehat g(\mathbb{R})\cup\{0\}$ is a compact connected subset of $\mathbb{C}$; in particular it is closed and equals
$\overline{\widehat g(\mathbb{R})}$. The conclusion follows from Lemma \ref{lem:mult-spectrum}. The same continuity and decay show that
$|\widehat g|$ attains its maximum and that $\|M_{\widehat g}\|=\|\widehat g\|_\infty$.

(ii) $T_g^{*}T_g$ is unitarily equivalent to $M_{|\widehat g|^{2}}$. The symbol $|\widehat g|^{2}$ is continuous and real-valued on the connected set $\mathbb{R}$, so its range is an interval; that interval attains its supremum $\|\widehat g\|_{\infty}^{2}$ and has infimum $0$, since $|\widehat g(\omega)|^{2}\to0$. Its closure is therefore $[0,\|\widehat g\|_{\infty}^{2}]$, and Lemma  \ref{lem:mult-spectrum} applies.

(iii) If $\widehat g\neq 0$ a.e.\ and $T_gm=0$, then $\widehat g\,\widehat m=0$ a.e., hence $\widehat m=0$ a.e.\ and $m=0$. If instead $Z:=\{\widehat g=0\}$ has positive measure, choose $E\subseteq Z$ with $0<|E|<\infty$ and let $m:=\mathcal{F}^{-1}\mathbf{1}_{E}$; then $m\neq0$ while $T_gm=0$.

(iv) Since $T_g$ is injective, $T_g^{-1}$ is bounded on $\operatorname{Ran}(T_g)$ if and only if $T_g$ is bounded from below. If
$c:=\operatorname*{ess\,inf}_\omega|\widehat g(\omega)|>0$, then by Plancherel's identity $\|T_gm\|_{L^2}\geqslant c\,\|m\|_{L^2}$ for every $m$. If $c=0$, then for each $n$ the set $\{|\widehat g|<1/n\}$ has positive measure; choosing a subset $E_n'$ of finite positive measure and $m_n:=\mathcal{F}^{-1}\mathbf{1}_{E_n'}$ gives $\|T_gm_n\|_{L^2}\leqslant n^{-1}\|m_n\|_{L^2}$, so $T_g$ is not bounded from
below. Finally, for $g\in L^1(\mathbb{R})$ one has $\widehat g(\omega)\to0$ as $|\omega|\to\infty$, so $\{|\widehat g|<\varepsilon\}$ contains a neighbourhood of infinity for every $\varepsilon>0$ and therefore has positive measure; hence $\operatorname*{ess\,inf}_\omega|\widehat g|=0$ always.
\end{proof}

\begin{proof}[Proof of Lemma \ref{lem:essinf}]
Since $g\in L^1(\mathbb R)$, $\widehat g$ is continuous, so one can
choose $\omega_0>0$ as in the statement. For $|\omega|\leq\omega_0$,
$d_\beta(\omega)\geq|\widehat g(\omega)|^2\geq\gamma_0^2/4$.
For $|\omega|\geq\omega_0$, monotonicity of $1-e^{-\beta^2\omega^2/2}$
as a function of $|\omega|$ gives
\[
d_\beta(\omega)\geq |1-\widehat\varphi_\beta(\omega)|^2
\geq (1-e^{-\beta^2\omega_0^2/2})^2.
\]
Taking the smaller of these two positive bounds proves the claim.
\end{proof}

\newcommand{\muu}{m_{\boldsymbol{u}}}
\newcommand{\cb}{C_{\beta}}
\newcommand{\tg}{T_{g}}
\newcommand{\db}{d_{\beta}}
\newcommand{\mfu}{\hat{m}(\omega)}
\newcommand{\jb}{J_{\beta}(m)}
\newcommand{\mvn}{m_{\boldsymbol{v}}}
\newcommand{\muf}{\hat{m}_{\boldsymbol{u}}}

\begin{proof}[Proof of Proposition \ref{prop:wellposed}]
Set $A_\beta=T_g^*T_g+(I-C_\beta)^*(I-C_\beta)$ and
$b=T_g^*C_\beta m_{\boldsymbol u}$. Both convolution operators are bounded
on $L^2(\mathbb R)$ by Young's inequality. In the Fourier domain,
$A_\beta$ is multiplication by $d_\beta$. The lower bound in
Lemma~\ref{lem:essinf} therefore gives a bounded inverse, with symbol
$1/d_\beta$, and Plancherel's identity gives
$\langle A_\beta h,h\rangle\geq c_\beta\|h\|_{L^2}^2$ for every $h\in L^2$.

Expanding the squared norms in $J_\beta$ yields
\[
J_\beta(m;m_{\boldsymbol u})=
\tfrac12\langle A_\beta m,m\rangle-\operatorname{Re}\langle b,m\rangle
+\tfrac12\|C_\beta m_{\boldsymbol u}\|_{L^2}^2.
\]
Subtracting $\tfrac12 c_\beta\|m\|_{L^2}^2$ leaves a convex functional,
so $J_\beta$ is strongly convex with modulus $c_\beta$. It is coercive
because its quadratic term dominates $\tfrac12 c_\beta\|m\|_{L^2}^2$
and its linear term is bounded below by $-\|b\|_{L^2}\|m\|_{L^2}$.
For $m_*=A_\beta^{-1}b$, expansion about $m_*$ gives
$J_\beta(m_*+h;m_{\boldsymbol u})-J_\beta(m_*;m_{\boldsymbol u})
=\tfrac12\langle A_\beta h,h\rangle$, proving unique minimality.
Taking Fourier transforms of $A_\beta m_*=b$ gives the stated filter.

For $|\omega|\leq\omega_0$, one has
$|\Phi_\beta(\omega)|\leq 1/|\widehat g(\omega)|\leq 2/\gamma_0$.
For $|\omega|\geq\omega_0$, apply $a^2+s^2\geq 2as$ with
$a=|\widehat g(\omega)|$ and $s=1-\widehat\varphi_\beta(\omega)>0$.
If $a>0$, this gives
$|\Phi_\beta(\omega)|\leq 1/(2s)\leq 1/[2(1-e^{-\beta^2\omega_0^2/2})]$;
if $a=0$, the filter vanishes there. These bounds give $\Lambda_\beta$.
For $0\leq x\leq 1$, concavity gives $1-e^{-x}\geq (1-e^{-1})x$.
Using $x=\beta^2\omega_0^2/2$ and bounding the maximum by the sum
yields the stated small-$\beta$ estimate.

Finally, Plancherel's identity bounds the multiplier norm above by
$\|\Phi_\beta\|_\infty$. For the reverse bound, use a function whose
Fourier transform is the indicator of a finite positive-measure subset of
$\{|\Phi_\beta|>\|\Phi_\beta\|_\infty-\varepsilon\}$ and let
$\varepsilon\downarrow 0$.
\end{proof}

\bibliographystyle{acm}
\bibliography{mybibfile.bib}
\end{document}